\documentclass[11pt]{article}
\usepackage[T1]{fontenc}
\usepackage{lmodern,microtype,amsmath,amssymb,amsthm,mathtools}
\usepackage{needspace}
\usepackage[a4paper,hmargin=22.5mm,vmargin=25mm]{geometry}
\usepackage{xcolor}
\definecolor{refblue}{RGB}{21,62,114}
\usepackage[colorlinks=true,allcolors=refblue,bookmarksnumbered=true]{hyperref}
\hypersetup{pdftitle={Sharp weighted fractional Hardy inequalities of Triebel--Lizorkin type on convex domains: The case p \unichar{8805} q}}
\allowdisplaybreaks[1]
\numberwithin{equation}{section}
\newtheorem{theorem}{Theorem}[section]
\newtheorem{lemma}[theorem]{Lemma}
\newtheorem{proposition}[theorem]{Proposition}
\newtheorem{corollary}[theorem]{Corollary}
\theoremstyle{remark}

\newcommand{\R}{\mathbb R}
\newcommand{\Sph}{\mathbb S}
\newcommand{\E}{\mathcal E}
\newcommand{\W}{\mathcal W}
\newcommand{\dd}{\,\mathrm d}
\DeclareMathOperator{\dist}{dist}
\DeclareMathOperator{\supp}{supp}
\newcommand{\T}{\mathcal T}
\newcommand{\D}{\mathcal D}
\newcommand{\eps}{\varepsilon}
\newcommand{\authoremails}{%
  \href{mailto:yongyang@zjut.edu.cn}{yongyang@zjut.edu.cn} (Y.~Jin),\quad
  \href{mailto:tangli42@westlake.edu.cn}{tangli42@westlake.edu.cn} (L.~Tang)}
\title{Sharp weighted fractional Hardy inequalities\\
of Triebel--Lizorkin type on convex domains%
\thanks{\textit{Funding information.} NNSF of China (12071431).}\\[.22em]
{\Large The case $p\geq q$}}
\author{Yongyang Jin\textsuperscript{a}
and Li Tang\textsuperscript{b,}%
\thanks{Corresponding author.\protect\newline\protect\hspace*{1.8em}\protect\authoremails}}
\date{}
\hypersetup{pdfauthor={Yongyang Jin and Li Tang}}

\makeatletter
\renewcommand{\@maketitle}{%
  \begingroup
  \centering
  {\LARGE\@title\par}
  \vskip 1em
  {\large\@author\par}
  \vskip .5em
  {\small
   \textsuperscript{a}\,School of Mathematical Sciences, Zhejiang University of Technology, Hangzhou, China\par
   \textsuperscript{b}\,Institute for Theoretical Sciences, Westlake University, Hangzhou, 310030, China\par}
  \endgroup
  \vskip .45em}
\makeatother
\begin{document}
\setlength{\abovedisplayskip}{8pt plus 2pt minus 3pt}
\setlength{\belowdisplayskip}{8pt plus 2pt minus 3pt}
\begingroup
\makeatletter
\renewcommand{\@fnsymbol}[1]{\ifcase#1\or\ensuremath{\star}\or\ensuremath{\ast}\else\@ctrerr\fi}
\makeatother
\maketitle
\endgroup

\begin{abstract}
We determine the sharp constant in a regional fractional Hardy inequality
with inner exponent $p$, outer exponent $q$, and boundary weights
$\delta(x)^\alpha$ and $\delta(y)^\beta$. Here $\delta$ denotes distance to
the boundary, $1<q\le p<\infty$, $0<s<1$, and $\alpha,\beta\ge0$.
On every bounded convex domain the constant is positive exactly when
$\kappa=sq-\alpha-\beta q/p>1$. In this range it equals the $q/p$ power
of the product of a spherical moment and a one-dimensional integral, and
no nonzero function attains equality in the energy completion.
The same formula holds on unbounded convex domains when an explicit
tail integral is finite. The proof combines a one-sided dilation inequality
with an angular average determined by the gradient of $\delta$.
Test functions supported near a boundary point give sharpness even
when every nonzero test function on the half-space has infinite energy.
We also allow bounded positive nonincreasing multipliers and prove a
directional inequality on open sets with finite tail, with a coefficient
that is sharp on each convex domain in this class.
\end{abstract}


\section{Introduction and main results}

Let $\Omega$ be a nonempty proper open subset of $\R^d$ and write
$\delta(x)=\delta_\Omega(x)=\dist(x,\partial\Omega)$ for $x\in\Omega$.
We write $B_R=B(0,R)$ and use $C$ for a positive constant that may
change from line to line. Throughout the paper we assume
\begin{equation}\label{eq:range}
 d\ge1,\qquad 0<s<1,\qquad 1<q\le p<\infty,\qquad
 \alpha,\beta\ge0.
\end{equation}
Set
\begin{equation}\label{eq:parameters}
 \kappa=sq-\alpha-\frac{\beta q}{p},\qquad
 \gamma=\frac{(d+sp)q}{p}.
\end{equation}
Our starting point is the pair of functionals
\begin{align}
 \E_\Omega^{\alpha,\beta}[u]
 &=\int_\Omega\delta(x)^\alpha
 \left(\int_\Omega
 \frac{|u(x)-u(y)|^p\delta(y)^\beta}{|x-y|^{d+sp}}\dd y
 \right)^{q/p}\dd x,\label{eq:energy}\\
 \W_\Omega^{\alpha,\beta}[u]
 &=\int_\Omega\frac{|u(x)|^q}{\delta(x)^\kappa}\dd x.
 \label{eq:hardy}
\end{align}
As in~\cite{K}, $p$ is the inner exponent and $q$ the outer exponent.
We call $(\E_\Omega^{\alpha,\beta})^{1/q}$ a \emph{regional seminorm of
Triebel--Lizorkin type}. Both variables in \eqref{eq:energy} range over
$\Omega$. All sharp constants below refer to this choice of seminorm.

For $p=q$, the sharp half-space inequality was proved by Bogdan and
Dyda~\cite{BD} in the quadratic case and by Frank and Seiringer~\cite{FS}
for general exponents. Loss and Sloane~\cite{LS} obtained the convex-domain
inequality by integrating over lines. Dyda and Kijaczko~\cite{DK}
developed its weighted counterpart. Hardy inequalities for Triebel--Lizorkin
spaces under geometric conditions on the boundary were studied by
Ihnatsyeva and V\"ah\"akangas~\cite{IV1,IV2}. Kijaczko~\cite{K} studied
sharp mixed difference inequalities on the whole space and on a half-space.

When $q<p$, two issues arise in passing from a half-space to a convex
domain. First, the power $q/p$ in \eqref{eq:energy} is taken before
integration in $x$. Replacing the angular norm by an ordinary average
can therefore reduce the constant, even on a half-space
(Section~\ref{sec:directional}). To retain the sharp constant, we weight
the direction $\omega$ at $x$ by $|\nabla\delta(x)\cdot\omega|^{sp}$.

Second, a nonzero smooth test function may have infinite energy on the
half-space and finite energy on the domain of interest. We therefore
prove sharpness directly on the given domain. Near a point where an
interior ball touches the boundary, a rotation makes the boundary a graph
whose Lipschitz constant can be taken arbitrarily small.

\subsection{The weighted constant}

For $\kappa\ge1$, define the exponent $\eta$, the spherical moment
$A_{d,sp}$ and the constants $J_{\alpha,\beta}$ and $D_{d,s,p,q}^{\alpha,\beta}$ by
\begin{align}
 \eta&=\frac{\kappa-1}{q}=s-\frac{1+\alpha}{q}-\frac{\beta}{p},
 & A_{d,sp}&=\frac{\pi^{(d-1)/2}\Gamma((1+sp)/2)}
                     {\Gamma((d+sp)/2)},\label{eq:A}\\
 J_{\alpha,\beta}
 &=\int_0^\infty\frac{t^\beta|1-t^\eta|^p}{|1-t|^{1+sp}}\dd t,
 & D_{d,s,p,q}^{\alpha,\beta}
 &=(A_{d,sp}J_{\alpha,\beta})^{q/p} .\label{eq:J}
\end{align}
In particular, $A_{1,sp}=1$. Define
\begin{equation}\label{eq:best}
 C_*(\Omega;\alpha,\beta)=
 \inf_{0\ne u\in C_c^\infty(\Omega)}
 \frac{\E_\Omega^{\alpha,\beta}[u]}{\W_\Omega^{\alpha,\beta}[u]},
 \qquad
 \T_\alpha(\Omega)=
 \int_\Omega\frac{\delta(x)^\alpha}{(1+|x|)^\gamma}\dd x .
\end{equation}
The quotient may equal $+\infty$. Translating the origin does not affect
finiteness of the tail integral, since for each fixed $a\in\R^d$ the
ratio $(1+|x-a|)/(1+|x|)$ lies between $(1+|a|)^{-1}$ and $1+|a|$.

\Needspace{12\baselineskip}
\begin{theorem}[Weighted Hardy inequality on convex domains]\label{thm:main}
Assume \eqref{eq:range} and let $\Omega\subsetneq\R^d$ be nonempty, open
and convex.
\begin{enumerate}
\item If $\kappa>1$ and $\T_\alpha(\Omega)<\infty$, then for every
$u\in C_c^\infty(\Omega)$,
\begin{equation}\label{eq:main}
 \int_\Omega\delta(x)^\alpha
 \left(\int_\Omega
 \frac{|u(x)-u(y)|^p\delta(y)^\beta}{|x-y|^{d+sp}}\dd y
 \right)^{q/p}\dd x
 \ge D_{d,s,p,q}^{\alpha,\beta}
 \int_\Omega\frac{|u(x)|^q}{\delta(x)^\kappa}\dd x .
\end{equation}
The constant is optimal for this $\Omega$. The inequality is strict for
every measurable $u$ with finite energy and
$0<\W_\Omega^{\alpha,\beta}[u]<\infty$.
\item If $\kappa=1$ and $\T_\alpha(\Omega)<\infty$, then
$C_*(\Omega;\alpha,\beta)=0$. If $\kappa<1$ and $\Omega$ is bounded,
then $C_*(\Omega;\alpha,\beta)=0$ as well.
\item If $\T_\alpha(\Omega)=\infty$, then every nonzero
$u\in C_c^\infty(\Omega)$ has infinite energy.
\end{enumerate}
Consequently, for every bounded convex domain,
\begin{equation}\label{eq:classification}
 C_*(\Omega;\alpha,\beta)=
 \begin{cases}
 D_{d,s,p,q}^{\alpha,\beta}, & sq>1+\alpha+\beta q/p,\\
 0, & sq\le 1+\alpha+\beta q/p .
 \end{cases}
\end{equation}
\end{theorem}

The proof of the lower bound in \eqref{eq:main} uses only
\eqref{eq:range} and $\kappa>1$. The tail condition ensures that the
energy is finite on test functions. On the half-space
$H=\{x\in\R^d:x_d>0\}$, polar coordinates give
$\T_\alpha(H)<\infty$ exactly when $\gamma>d+\alpha$
(Section~\ref{sec:sharp}). Thus part~1 of Theorem~\ref{thm:main} applies
to every convex domain if
\begin{equation}\label{eq:half-range}
 s>\max\left\{\frac{1+\alpha}{q}+\frac{\beta}{p},\
             d\left(\frac1q-\frac1p\right)+\frac{\alpha}{q}\right\}.
\end{equation}
Indeed, the first bound gives $\kappa>1$. For any $z\in\partial\Omega$,
$\delta(x)\le |x-z|\le (1+|z|)(1+|x|)$, so the second bound gives
integrability at infinity by comparison with $(1+|x|)^{\alpha-\gamma}$.
On bounded domains, the second restriction in \eqref{eq:half-range} is
unnecessary, since
\[
 \T_\alpha(\Omega)
 \le |\Omega|\,\operatorname{diam}(\Omega)^\alpha
 <\infty.
\]
For instance, when $d=3$, $p=4$, $q=2$, $s=3/4$ and
$\alpha=\beta=0$, we have $\kappa=3/2$ and $\gamma=3$. Every ball has the
positive constant in \eqref{eq:classification}, whereas the outer integral
on $H$ diverges logarithmically for every nonzero test function.

When $\alpha=\beta=0$ we write $\E_\Omega$ and $\W_\Omega$ for the two
functionals. For $sq\ge1$ we also write $J_0=J_{0,0}$ and
$D_0=D_{d,s,p,q}^{0,0}$.

\begin{corollary}[Unweighted case]\label{cor:unweighted}
Let $\Omega$ be a nonempty proper convex open set. If $sq>1$ and
$\T_0(\Omega)<\infty$, then
\[
 \inf_{0\ne u\in C_c^\infty(\Omega)}
 \frac{\E_\Omega[u]}{\displaystyle\int_\Omega |u|^q\delta^{-sq}\dd x}
 =
 \left(A_{d,sp}\int_0^\infty
 \frac{|1-t^{s-1/q}|^p}{|1-t|^{1+sp}}\dd t\right)^{q/p}.
\]
If $sq=1$ and $\T_0(\Omega)<\infty$, or if $sq<1$ and $\Omega$ is
bounded, the infimum is zero.
\end{corollary}

\subsection{Comparison with the half-space formula}
Inverting $t$ on $(1,\infty)$ in \eqref{eq:J} gives
\begin{equation}\label{eq:Junit}
 J_{\alpha,\beta}
 =\int_0^1\frac{(t^\beta+t^\lambda)|1-t^\eta|^p}{(1-t)^{1+sp}}\dd t,
 \qquad \lambda=\frac{p(1+\alpha)}q-1 .
\end{equation}
Indeed, $sp-1-\beta-p\eta=\lambda$. Since $\lambda,\beta\ge0$, the
integrand is bounded near zero. Near one it is $O((1-t)^{p-1-sp})$,
which is integrable because $s<1$. Thus $J_{\alpha,\beta}$ is finite.
It is positive for $\kappa>1$ and vanishes for $\kappa=1$.
When $p=q$, we have $\lambda=\alpha$. In the common parameter range
this gives the convex-domain constant of Dyda and Kijaczko
(see~\cite[Theorem~4, Eq.~(6)]{DK} in the arXiv version).
In particular, for $p=q$ and $sp>1$,
\begin{equation}\label{eq:diagonal}
 D_0=2A_{d,sp}\int_0^1\frac{(1-t^{s-1/p})^p}{(1-t)^{1+sp}}\dd t .
\end{equation}

To compare \eqref{eq:Junit} with the half-space calculation in~\cite{K},
note that the exponent written as $-\gamma/q$ in the proof of
Theorem~2 there is our $\eta$. The dilation argument in that proof
gives the integral over $(0,\infty)$ in \eqref{eq:J}. On $(0,1)$ the
prefactor in formula~(8) of version~1 of~\cite{K} satisfies
\[
 t^{sp-1}(t^{-\beta}+t^{-\lambda})
 =t^{p\eta}(t^\beta+t^\lambda).
\]
Thus this prefactor must be paired with $|1-t^{-\eta}|^p$ to recover
\eqref{eq:Junit}, since $t^{p\eta}|1-t^{-\eta}|^p=|1-t^\eta|^p$.
We use \eqref{eq:J} throughout. We also check the tail separately in
Lemma~\ref{lem:tail}. For $d>1$ and $q<p$, the bound on $\alpha$ in
formula~(6) of~\cite{K} does not by itself imply $\gamma>d+\alpha$,
as the example following \eqref{eq:half-range} shows.

\subsection{Nonincreasing multipliers}
Let $m=(m_0,m_1)$ consist of two bounded, positive, nonincreasing
measurable functions on $(0,\infty)$. Set
\[
 w_0(t)=t^\alpha m_0(t),\qquad w_1(t)=t^\beta m_1(t),
 \qquad h(t)=t^{-\kappa}m_0(t)m_1(t)^{q/p} .
\]
For fixed $\alpha,\beta$ write
\begin{align}
 \E_m[u]&=\int_\Omega w_0(\delta(x))
 \left(\int_\Omega
 \frac{|u(x)-u(y)|^p w_1(\delta(y))}{|x-y|^{d+sp}}\dd y
 \right)^{q/p}\dd x,\label{eq:Em}\\
 \W_m[u]&=\int_\Omega |u(x)|^q h(\delta(x))\dd x,\qquad
 \T_m=\int_\Omega\frac{w_0(\delta(x))}{(1+|x|)^\gamma}\dd x .
 \label{eq:Wm}
\end{align}
We suppress $\Omega$ in this notation. The identity
$h(t)=t^{-sq}w_0(t)w_1(t)^{q/p}$ explains the different powers of the
two multipliers in the Hardy weight.

\Needspace{19\baselineskip}
\begin{theorem}[Weighted Hardy inequality with nonincreasing multipliers]\label{thm:mult}
Assume \eqref{eq:range}. Let $\Omega\subsetneq\R^d$ be nonempty, open
and convex, and let $m_0,m_1$ be as above. If $\kappa>1$ and
$\T_m<\infty$, then every $u\in C_c^\infty(\Omega)$ satisfies
\begin{align}
 &\int_\Omega \delta(x)^\alpha m_0(\delta(x))
 \left(\int_\Omega
 \frac{|u(x)-u(y)|^p\,\delta(y)^\beta m_1(\delta(y))}
 {|x-y|^{d+sp}}\dd y\right)^{q/p}\dd x \notag\\
 &\qquad\ge D_{d,s,p,q}^{\alpha,\beta}
 \int_\Omega
 \frac{|u(x)|^q\,m_0(\delta(x))\,m_1(\delta(x))^{q/p}}
 {\delta(x)^{sq-\alpha-\beta q/p}}\dd x .
 \label{eq:mult-main}
\end{align}
The coefficient is optimal for each such $\Omega$ and each pair
$(m_0,m_1)$. Inequality \eqref{eq:mult-main} is strict for every
measurable $u$ with $\E_m[u]<\infty$ and $0<\W_m[u]<\infty$.

More generally, the best constant in the following cases is
\begin{align}
 C_{*,m}(\Omega)
 &:=\inf_{0\ne u\in C_c^\infty(\Omega)}
       \frac{\E_m[u]}{\W_m[u]} \notag\\
 &=\begin{cases}
 (A_{d,sp}J_{\alpha,\beta})^{q/p}, & \kappa>1,\quad \T_m<\infty,\\
 0, & \kappa=1,\quad \T_m<\infty,\\
 0, & \kappa<1,\quad \Omega\text{ bounded},\\
 +\infty, & \T_m=\infty .
 \end{cases}
 \label{eq:mult-best}
\end{align}
In the last case $\E_m[u]=\infty$ for every nonzero
$u\in C_c^\infty(\Omega)$.
\end{theorem}

For example, one may take $m_i(t)=(1+t)^{-a_i}e^{-b_i t}$ with
$a_i,b_i\ge0$. When $\kappa\ge1$, the inequality $\beta<sp$ is automatic.
Lemma~\ref{lem:tail} then shows that only the outer multiplier can affect
whether test functions have finite energy.

We prove Theorems~\ref{thm:main} and~\ref{thm:mult} together. The
one-dimensional estimate in Section~\ref{sec:one} applies separately on
the increasing and decreasing parts of each distance profile.
Section~\ref{sec:lower} combines the resulting estimates over all directions.
Section~\ref{sec:sharp} treats the tail and constructs test functions for
$\kappa\ge1$. Section~\ref{sec:threshold} covers $\kappa<1$ on bounded
domains and identifies the energy completion. Section~\ref{sec:directional}
gives an inequality in terms of directional distances without assuming
convexity.

\Needspace{16\baselineskip}
\section{A one-sided inequality with two monotone weights}\label{sec:one}

The estimate below imposes no boundary condition at $L$. Along a line
in a convex domain the distance to the boundary can first increase and
then decrease. We will apply the estimate from each finite endpoint,
stopping where the corresponding monotone part ends.

\begin{lemma}\label{lem:dilation}
Assume \eqref{eq:range} and $\kappa>1$. Let $0<L\le\infty$, and let
$\mu,\nu$ be positive, bounded, nonincreasing measurable functions on
$(0,L)$. If $f$ is measurable and
\[
 M=\int_0^L |f(x)|^q\mu(x)\nu(x)^{q/p} x^{-\kappa}\dd x<\infty ,
\]
then
\begin{equation}\label{eq:oneside}
 Q[f]:=\int_0^L\mu(x)x^\alpha
 \left(\int_0^L
 \frac{|f(x)-f(y)|^p\nu(y)y^\beta}{|x-y|^{1+sp}}\dd y\right)^{q/p}\dd x
 \ge J_{\alpha,\beta}^{q/p} M .
\end{equation}
The inequality is strict if $M>0$.
\end{lemma}

\begin{proof}
The cases $M=0$ and $Q[f]=\infty$ are immediate. Assume that $M>0$
and $Q[f]<\infty$, and take a Borel representative of $f$.

\smallskip\noindent\emph{Separating the dilation parameter.}
For $t>0$, both $x$ and $tx$ must belong to $(0,L)$. Accordingly, set
\[
 X_t=(0,\min\{L,L/t\}),\qquad
 N_t(g)=\left(\int_{X_t}|g(x)|^q\mu(x)\nu(tx)^{q/p}
                      x^{-\kappa}\dd x\right)^{1/q},
 \qquad B(t)=N_t(f-f(t\,\cdot)).
\]
With $y=tx$, the powers of $x$ combine to give
$\alpha+(\beta-sp)q/p=-\kappa$. Hence
\[
 Q[f]=\int_0^L\mu(x)x^{-\kappa}
 \left(\int_0^{L/x}\frac{t^\beta|f(x)-f(tx)|^p\nu(tx)}
 {|1-t|^{1+sp}}\dd t\right)^{q/p}\dd x .
\]
Consider the measures
\[
 \dd\xi(x)=\mu(x)x^{-\kappa}\dd x \quad (0<x<L),\qquad
 \dd\sigma(t)=\frac{t^\beta}{|1-t|^{1+sp}}\dd t
 \quad (t>0,\ t\ne1).
\]
For $x\in X_t$ set $G(x,t)=|f(x)-f(tx)|^q\nu(tx)^{q/p}$ and set
$G(x,t)=0$ for $x\notin X_t$. Minkowski's integral inequality in
$L^{p/q}(\dd\sigma)$, with $p/q\ge1$, gives
\[
 Q[f]=\int_0^L\|G(x,\cdot)\|_{L^{p/q}(\dd\sigma)}\dd\xi(x)
 \ge \left\|\int_0^L G(x,\cdot)\dd\xi(x)\right\|_{L^{p/q}(\dd\sigma)} .
\]
Raising both sides to the power $p/q$ yields
\begin{align}
 Q[f]^{p/q}
 &\ge\int_0^\infty\frac{t^\beta}{|1-t|^{1+sp}}
 \left(\int_{X_t}|f(x)-f(tx)|^q\mu(x)\nu(tx)^{q/p}
                       x^{-\kappa}\dd x\right)^{p/q}\dd t
 \notag\\
 &=\int_0^\infty\frac{t^\beta B(t)^p}{|1-t|^{1+sp}}\dd t .
 \label{eq:dilation-minkowski}
\end{align}
The application of Minkowski's inequality can be justified first on
sets of finite measure with bounded integrands, and then by monotone
convergence. In particular, $B(t)<\infty$ for almost every $t$.

\smallskip\noindent\emph{Comparing the two norms.}
The change of variables $v=tx$ transfers the dilation from $\nu$
to $\mu$. For $0<t<1$, we have $X_t=(0,L)$, $\nu(tx)\ge\nu(x)$
and $\mu(v/t)\le\mu(v)$ for $0<v<tL$. Therefore
\begin{align*}
 N_t(f)^q&\ge M,\\
 N_t(f(t\,\cdot))^q
 &=t^{\kappa-1}\int_0^{tL}|f(v)|^q
       \mu(v/t)\nu(v)^{q/p} v^{-\kappa}\dd v
 \le t^{\kappa-1}M .
\end{align*}
For $t>1$, we have $X_t=(0,L/t)$, and the monotonicity comparisons
reverse. Now $v=tx$ ranges over all of $(0,L)$, so
\begin{align*}
 N_t(f)^q&\le M,\\
 N_t(f(t\,\cdot))^q
 &=t^{\kappa-1}\int_0^L|f(v)|^q
       \mu(v/t)\nu(v)^{q/p} v^{-\kappa}\dd v
 \ge t^{\kappa-1}M .
\end{align*}
In each case the estimates give a finite upper bound for one norm.
If $B(t)<\infty$, the triangle inequality makes the other norm finite
as well. Since $\kappa-1=q\eta$, the reverse triangle inequality yields
\begin{equation}\label{eq:reverse}
 B(t)\ge |N_t(f)-N_t(f(t\,\cdot))|
       \ge |1-t^\eta|M^{1/q}
 \quad\text{for almost every }t>0 .
\end{equation}
Substituting \eqref{eq:reverse} into \eqref{eq:dilation-minkowski} gives
$Q[f]^{p/q}\ge J_{\alpha,\beta}M^{p/q}$, which proves \eqref{eq:oneside}.

\smallskip\noindent\emph{Excluding equality.}
Suppose that equality holds in \eqref{eq:oneside}. The density in
\eqref{eq:dilation-minkowski} is positive almost everywhere, so both
inequalities in \eqref{eq:reverse} must be equalities for almost every
$t\in(0,1)$. Fix one such $t$. The bounds for the two norms then force
\[
 N_t(f)=M^{1/q},\qquad N_t(f(t\,\cdot))=t^\eta M^{1/q}.
\]
Thus $N_t(f)=N_t(f-f(t\,\cdot))+N_t(f(t\,\cdot))$. By strict convexity
of $L^q$, the two summands of $f=(f-f(t\,\cdot))+f(t\,\cdot)$ are
positively proportional. Their norms determine the ratio, giving
$f(tx)=t^\eta f(x)$ almost everywhere. The density defining $N_t$ is
positive, and dilations preserve null sets. We may therefore iterate
this relation to obtain
\[
 f(t^n x)=t^{n\eta}f(x)
 \quad\text{for every integer }n\ge1\text{ and almost every }x\in(0,L).
\]
Put $w=\mu\nu^{q/p}$ and fix $0<R<L$. We compare the weighted mass on
$(0,R)$ with that on $(0,t^nR)$ by substituting $v=t^n x$ in the second step below.
\begin{align*}
 \int_0^R |f(x)|^q w(x)x^{-\kappa}\dd x
 &=t^{-nq\eta}\int_0^R |f(t^n x)|^q w(x)x^{-\kappa}\dd x\\
 &=t^{n(\kappa-1-q\eta)}
   \int_0^{t^nR}|f(v)|^q w(v/t^n)v^{-\kappa}\dd v\\
 &\le \int_0^{t^nR}|f(v)|^q w(v)v^{-\kappa}\dd v .
\end{align*}
The prefactor in the second line is one because $q\eta=\kappa-1$.
Moreover, $w(v/t^n)\le w(v)$ since $0<t<1$ and $w$ is nonincreasing.
As $t^nR\to0$, the last integral tends to zero by the absolute continuity
of the Lebesgue integral, since $M<\infty$. The left-hand side therefore
vanishes for every $0<R<L$, contradicting $M>0$.
\end{proof}

\section{The weighted lower bound on convex domains}\label{sec:lower}

\subsection{Concave distance profiles}
The restriction of $\delta$ to a line need not be the distance to the
endpoints of the resulting interval. We first identify the properties
of $\delta$ that allow us to use Lemma~\ref{lem:dilation} on such a line.
\begingroup
\setlength{\abovedisplayskip}{6pt plus 2pt minus 5pt}
\setlength{\belowdisplayskip}{6pt plus 2pt minus 5pt}
Let $B=B(0,1)$ denote the open unit ball. For sets $E,F\subset\R^d$
and $a,b>0$, we write
\[
 aE+bF=\{ax+by:x\in E,\ y\in F\}.
\]
We have $B(x,r)=x+rB$ and $aB+bB=(a+b)B$. For convex $\Omega$, $x,y\in\Omega$ and $0<\lambda<1$,
\begin{gather*}
 B\big((1-\lambda)x+\lambda y,(1-\lambda)\delta(x)+\lambda\delta(y)\big)
 =(1-\lambda)B(x,\delta(x))+\lambda B(y,\delta(y))\subset\Omega.\\
 \shortintertext{This gives}
 \delta((1-\lambda)x+\lambda y)
 \ge (1-\lambda)\delta(x)+\lambda\delta(y).
\end{gather*}
Thus $\delta$ is concave.
Moreover, $\delta$ is $1$-Lipschitz and
\begin{equation}\label{eq:eikonal}
 |\nabla\delta(x)|=1\quad\text{for almost every }x\in\Omega.
\end{equation}
In fact, at a differentiability point $x$ choose a nearest boundary
point $z$ and set $e=(x-z)/|x-z|$. For $0<t<\delta(x)$ the Lipschitz
bound and the distance to $z$ give $\delta(x-te)=\delta(x)-t$. Hence
$\nabla\delta(x)\cdot e=1$, and \eqref{eq:eikonal} follows by Rademacher's
theorem.

\begin{lemma}\label{lem:profile}
Assume \eqref{eq:range} and $\kappa>1$, and let $w_0,w_1,h$ be as in
Section~1. Let $I=(a,b)$ have possibly infinite endpoints. Suppose
$\rho:I\to(0,\infty)$ is concave, $1$-Lipschitz and tends to zero at each
finite endpoint. If $v$ is measurable and
$\int_I|v|^q h(\rho)\dd t<\infty$, then
\begin{align}
 &\int_I w_0(\rho(t))|\rho'(t)|^{sp-sq}
 \left(\int_I\frac{|v(t)-v(r)|^p w_1(\rho(r))}
 {|t-r|^{1+sp}}\dd r\right)^{q/p}\dd t \notag\\
 &\qquad\ge J_{\alpha,\beta}^{q/p}
       \int_I |v(t)|^q h(\rho(t))|\rho'(t)|^{sp}\dd t .
 \label{eq:profile}
\end{align}
If the right side is positive, the inequality is strict. On the left
the derivative factor is one when $p=q$. When $p>q$ we take the
integrand to be zero wherever $\rho'=0$.
\end{lemma}

\begin{proof}
A concave function has a nonincreasing right derivative, which agrees
with $\rho'$ almost everywhere. We use this representative throughout
the proof. Up to endpoints, its positive and negative sets are intervals
$I_+=(a,c)$ and $I_-=(e,b)$, either of which may be empty.

\smallskip\noindent\emph{The endpoints of the two branches.}
If $I_+$ is nonempty, then $a>-\infty$.
Indeed, choose a differentiability point $t_0\in I_+$ with
$\rho'(t_0)>0$. By concavity,
\[
 0<\rho(t)\le \rho(t_0)+\rho'(t_0)(t-t_0),\qquad t\in I.
\]
If $a=-\infty$, the right-hand side tends to $-\infty$ as
$t\to-\infty$, a contradiction. Similarly, if $I_-$ is nonempty,
then $b<\infty$.

\smallskip\noindent\emph{The increasing branch.}
Assume $I_+\ne\varnothing$ and write $t=a+x$ and $L=c-a$. We compare
the slope of the chord from $(a,0)$ to $(a+x,\rho(a+x))$ with the
derivative at $a+x$. Set
\[
 P(x)=\frac{\rho(a+x)}x,\qquad B(x)=\rho'(a+x),\qquad f(x)=v(a+x).
\]
Extend $\rho$ continuously to $a$ by setting $\rho(a)=0$. For
$0<x<y<L$, concavity gives
\[
 \rho(a+x)\ge
 \left(1-\frac{x}{y}\right)\rho(a)+\frac{x}{y}\rho(a+y)
 =\frac{x}{y}\rho(a+y).
\]
Dividing by $x$ yields $P(x)\ge P(y)$. Also, $P(x)\le1$ since
$\rho$ is $1$-Lipschitz. By the choice of $I_+$ and the representative
of $\rho'$, the function $B$ is positive and nonincreasing on $(0,L)$.
At each differentiability point $a+x$, the tangent line inequality gives
\[
 \rho(t)\le \rho(a+x)+B(x)(t-a-x),\qquad t\in I.
\]
Letting $t\downarrow a$ yields $0\le\rho(a+x)-xB(x)$, so
$0<B(x)\le P(x)\le1$ for almost every $x\in(0,L)$.

We now choose the weights in Lemma~\ref{lem:dilation} so that its
left-hand side is precisely the energy restricted to this branch. Set
\[
 \mu(x)=B(x)^{sp-sq}P(x)^\alpha m_0(\rho(a+x)),\qquad
 \nu(x)=P(x)^\beta m_1(\rho(a+x)).
\]
On $I_+$ the function $\rho$ is increasing, so both
$m_i(\rho(a+x))$ are nonincreasing in $x$. The other factors are
nonincreasing because $sp-sq,\alpha,\beta\ge0$. All factors are positive
and bounded, as required in Lemma~\ref{lem:dilation}.

To compute $M$, note that
$\rho(a+x)=xP(x)$, so $x^{-\kappa}=\rho(a+x)^{-\kappa}P(x)^\kappa$.
By the definition of $h$ and the identity $\kappa+\alpha+\beta q/p=sq$,
\begin{align*}
 \mu(x)\nu(x)^{q/p}x^{-\kappa}
 &=h(\rho(a+x))B(x)^{sp-sq}P(x)^{\kappa+\alpha+\beta q/p}\\
 &=h(\rho(a+x))B(x)^{sp-sq}P(x)^{sq}.
\end{align*}
Thus
\[
 M=\int_0^L |f(x)|^q h(\rho(a+x)) B(x)^{sp-sq}P(x)^{sq}\dd x .
\]
Since $0<B(x)\le P(x)\le1$ almost everywhere and $sp-sq\ge0$, we have
\[
 B(x)^{sp}=B(x)^{sp-sq}B(x)^{sq}
 \le B(x)^{sp-sq}P(x)^{sq}\le1.
\]
We multiply by $|f(x)|^q h(\rho(a+x))$ and integrate over $(0,L)$.
Returning to $t=a+x$ gives
\begin{equation}\label{eq:branch}
 \int_{I_+}|v|^q h(\rho)|\rho'|^{sp}\dd t
 \le M\le\int_{I_+}|v|^q h(\rho)\dd t<\infty .
\end{equation}

For $t\in I_+$, restricting the inner integral in \eqref{eq:profile}
to $I_+$ gives a lower bound. Under $t=a+x$ and $r=a+y$ the weights become
\[
 w_0(\rho(a+x))|\rho'(a+x)|^{sp-sq}=x^\alpha\mu(x),
 \qquad w_1(\rho(a+y))=y^\beta\nu(y).
\]
Since $|t-r|=|x-y|$ and $f(x)=v(a+x)$, this change of variables gives
\[
 \int_{I_+} w_0(\rho(t))|\rho'(t)|^{sp-sq}
 \left(\int_{I_+}\frac{|v(t)-v(r)|^p w_1(\rho(r))}
 {|t-r|^{1+sp}}\dd r\right)^{q/p}\dd t
 = Q[f],
\]
where $Q[f]$ is defined in \eqref{eq:oneside}.
Lemma~\ref{lem:dilation} and \eqref{eq:branch} now give
\[
 Q[f]\ge J_{\alpha,\beta}^{q/p}M
 \ge J_{\alpha,\beta}^{q/p}
 \int_{I_+}|v(t)|^q h(\rho(t))|\rho'(t)|^{sp}\dd t.
\]
If the last term is positive, then $M>0$ by \eqref{eq:branch}, so the
first inequality is strict by Lemma~\ref{lem:dilation}.

\smallskip\noindent\emph{The decreasing branch and the sum.}
If $I_-=(e,b)$ is nonempty, then $b<\infty$. We restrict both integrals
to $I_-$ and reflect the interval by setting $x=b-t$ and $y=b-r$.
This preserves $|t-r|=|x-y|$. The function
$x\mapsto\rho(b-x)$ is concave and $1$-Lipschitz on $(0,b-e)$, with
\[
 \lim_{x\downarrow0}\rho(b-x)=0,\qquad
 \frac{\dd}{\dd x}\rho(b-x)=-\rho'(b-x)=|\rho'(b-x)|>0
 \quad\text{a.e.}
\]
We can therefore apply the preceding argument to $\rho(b-x)$ and $v(b-x)$.

On $\{\rho'=0\}$ the right-hand integrand in \eqref{eq:profile} vanishes.
The outer integrand on the left is zero there by convention if $p>q$
and nonnegative if $p=q$. Summing the two branch estimates gives
\eqref{eq:profile}. If the right-hand side is positive, at least one
branch contributes a positive term. The estimate on that branch is
strict, so \eqref{eq:profile} is strict as well.

If $I=\R$, the endpoint argument rules out both branches. Thus $\rho'=0$
almost everywhere, so $\rho$ is constant by local absolute continuity
and the right-hand side of \eqref{eq:profile} vanishes.
\end{proof}
\endgroup

\subsection{An angular average depending on the distance gradient}
The two powers of $|\rho'|$ in \eqref{eq:profile} play different roles.
The power $sp-sq$ will come from Jensen's inequality, while the power
$sp$ will integrate to a constant independent of the point in $\Omega$.
Write $A=A_{d,sp}$ and use unnormalized surface measure on $\Sph^{d-1}$,
with counting measure on $\Sph^0$. For every unit vector $e$,
\begin{equation}\label{eq:moment}
 \frac12\int_{\Sph^{d-1}}|e\cdot\omega|^{sp}\dd\omega=A .
\end{equation}
For $d=1$ both sides equal one. For $d\ge2$, rotate $e$ to $e_d$
and substitute $u=\omega_d^2$ in the spherical integral. The same beta
integral arises in polar coordinates on $\R^{d-1}$, giving
\begin{equation}\label{eq:kernelmoment}
 A=\frac{|\Sph^{d-2}|}{2}
 \mathrm B\left(\frac{1+sp}{2},\frac{d-1}{2}\right)
 =\int_{\R^{d-1}}(1+|z|^2)^{-(d+sp)/2}\dd z .
\end{equation}
For $x\in\Omega$ and $\omega\in\Sph^{d-1}$ put
\begin{equation}\label{eq:F}
 F_\omega(x)=\int_{\{t:x+t\omega\in\Omega\}}
 \frac{|u(x)-u(x+t\omega)|^p w_1(\delta(x+t\omega))}
 {|t|^{1+sp}}\dd t .
\end{equation}
Integrating over both signs of $t$ counts each ray twice. Thus polar
coordinates give
\begin{equation}\label{eq:polar}
 \int_\Omega\frac{|u(x)-u(y)|^p w_1(\delta(y))}{|x-y|^{d+sp}}\dd y
 =\frac12\int_{\Sph^{d-1}}F_\omega(x)\dd\omega .
\end{equation}

\begin{proof}[Proof of the lower bound and strictness in
Theorems~\ref{thm:main} and~\ref{thm:mult}]
Assume $\kappa>1$, $\E_m[u]<\infty$ and $0<\W_m[u]<\infty$.
Take a Borel representative of $u$. We may define $\nabla\delta$ to be
a fixed unit vector on the null set where $\delta$ is not differentiable.

\smallskip\noindent\emph{Choosing the angular measure.}
For almost every $x$, \eqref{eq:eikonal} and \eqref{eq:moment}
allow us to define a probability measure by
\begin{equation}\label{eq:lambda}
 \dd\lambda_x(\omega)=\frac{|\nabla\delta(x)\cdot\omega|^{sp}}{2A}
                    \dd\omega .
\end{equation}
Write $b_\omega(x)=|\nabla\delta(x)\cdot\omega|$. At such a point $x$,
the directions perpendicular to $\nabla\delta(x)$ form a set of surface
measure zero (empty if $d=1$). We set $F_\omega(x)/b_\omega(x)^{sp}=0$
on this set. The mean of this quotient with respect to $\lambda_x$
is finite for almost every $x$ by \eqref{eq:polar} and $\E_m[u]<\infty$.
Applying Jensen's inequality to the concave function $t\mapsto t^{q/p}$
gives
\begin{align}
 \left(\frac12\int_{\Sph^{d-1}}F_\omega(x)\dd\omega\right)^{q/p}
 &=A^{q/p}\left(\int_{\Sph^{d-1}}
       \frac{F_\omega(x)}{b_\omega(x)^{sp}}\dd\lambda_x(\omega)\right)^{q/p}
       \notag\\
 &\ge \frac{A^{q/p-1}}2\int_{\Sph^{d-1}}
                b_\omega(x)^{sp-sq}F_\omega(x)^{q/p}\dd\omega .
 \label{eq:jensen}
\end{align}
Indeed, the density contributes $b_\omega^{sp}$ and the quotient
contributes $b_\omega^{-sq}$ wherever $b_\omega>0$. Their product is
exactly the factor required on the left of \eqref{eq:profile}.
At $b_\omega=0$ we use the conventions of Lemma~\ref{lem:profile}.

\smallskip\noindent\emph{Applying the interval estimate.}
Fix $\omega$. For $z\in\omega^\perp$ set
\[
 I_z=\{t\in\R:z+t\omega\in\Omega\},\qquad
 \rho_z(t)=\delta(z+t\omega)\quad(t\in I_z).
\]
By convexity, each nonempty $I_z$ is an interval. The profile $\rho_z$
is concave and $1$-Lipschitz and vanishes at every finite endpoint.
Rademacher's theorem and Fubini's theorem give
$|\rho_z'(t)|=b_\omega(z+t\omega)$ for almost every $(z,t)$ with $t\in I_z$.

The orthogonal decomposition $x=z+t\omega$ gives $\dd x=\dd t\,\dd z$.
By Tonelli's theorem,
\[
 \W_m[u]=\int_{\omega^\perp}\int_{I_z}
 |u(z+t\omega)|^q h(\rho_z(t))\dd t\dd z<\infty.
\]
Thus the inner integral is finite for almost every $z\in\omega^\perp$.
For $t\in I_z$, denote the integration variable in \eqref{eq:F} by
$\tau$ and set $r=t+\tau$. Since $z+(t+\tau)\omega\in\Omega$ if and
only if $r\in I_z$, we obtain
\[
 F_\omega(z+t\omega)=\int_{I_z}
 \frac{|u(z+t\omega)-u(z+r\omega)|^p w_1(\rho_z(r))}
 {|t-r|^{1+sp}}\dd r.
\]
For almost every $z$ with $I_z\ne\varnothing$, we can therefore apply
Lemma~\ref{lem:profile} on $I_z$ with $v(t)=u(z+t\omega)$ and
$\rho=\rho_z$. Using $|\rho_z'(t)|=b_\omega(z+t\omega)$, we find
\begin{align*}
 &\int_{I_z}w_0(\rho_z(t))\,b_\omega(z+t\omega)^{sp-sq}
 F_\omega(z+t\omega)^{q/p}\dd t\\
 &\qquad\ge J_{\alpha,\beta}^{q/p}\int_{I_z}
 |u(z+t\omega)|^q h(\rho_z(t))\,b_\omega(z+t\omega)^{sp}\dd t.
\end{align*}
Integrating over $z\in\omega^\perp$ and using the same orthogonal
decomposition on both sides gives
\begin{equation}\label{eq:direction}
 \int_\Omega w_0(\delta)b_\omega^{sp-sq}F_\omega^{q/p}\dd x
 \ge J_{\alpha,\beta}^{q/p}
 \int_\Omega |u|^q h(\delta)b_\omega^{sp}\dd x .
\end{equation}
In dimension one, $\omega^\perp=\{0\}$ carries counting measure.

\smallskip\noindent\emph{Strictness after integration.}
Suppose first that the right-hand side of \eqref{eq:direction}
is positive for a given $\omega$. Then
\[
 0<\int_\Omega |u|^q h(\delta)b_\omega^{sp}\dd x
 =\int_{\omega^\perp}\int_{I_z}|u(z+t\omega)|^q h(\rho_z(t))
       |\rho_z'(t)|^{sp}\dd t\dd z.
\]
Thus the inner integral is positive for a set of $z\in\omega^\perp$
of positive measure. For almost every such $z$, Lemma~\ref{lem:profile}
gives a strict inequality on $I_z$. Since the right-hand side of
\eqref{eq:direction} is bounded above by
$J_{\alpha,\beta}^{q/p}\W_m[u]<\infty$, the inequality remains strict after integration over $z$.

It remains to check that such directions have positive surface measure.
By \eqref{eq:eikonal} and \eqref{eq:moment},
$\int_{\Sph^{d-1}} b_\omega(x)^{sp}\dd\omega=2A$ for almost every $x$.
Tonelli's theorem therefore gives
\begin{align*}
 \int_{\Sph^{d-1}}\int_\Omega |u|^q h(\delta)b_\omega^{sp}\dd x\dd\omega
 &=\int_\Omega |u|^q h(\delta)
    \left(\int_{\Sph^{d-1}}b_\omega(x)^{sp}\dd\omega\right)\dd x\\
 &=2A\W_m[u]>0.
\end{align*}
Since $J_{\alpha,\beta}>0$, it follows that \eqref{eq:direction}
is strict on a set of directions of positive surface measure.

We can now integrate \eqref{eq:jensen} in $x$ and use
\eqref{eq:direction} in the resulting spherical integral. By
\eqref{eq:polar} and Tonelli's theorem,
\begin{align*}
 \E_m[u]
 &=\int_\Omega w_0(\delta)
   \left(\frac12\int_{\Sph^{d-1}}F_\omega(x)\dd\omega\right)^{q/p}\dd x\\
 &\ge \frac{A^{q/p-1}}2\int_{\Sph^{d-1}}\int_\Omega
       w_0(\delta)b_\omega^{sp-sq}F_\omega^{q/p}\dd x\dd\omega\\
 &> \frac{A^{q/p-1}J_{\alpha,\beta}^{q/p}}2
       \int_{\Sph^{d-1}}\int_\Omega |u|^q h(\delta)
       b_\omega^{sp}\dd x\dd\omega\\
 &=\frac{A^{q/p-1}J_{\alpha,\beta}^{q/p}}2\cdot 2A\W_m[u]
   =(A J_{\alpha,\beta})^{q/p}\W_m[u].
\end{align*}
Taking $m_0=m_1=1$ gives the assertion for the power weights.
\end{proof}

\section{Sharpness by local test functions near the boundary}\label{sec:sharp}

The upper bound involves two different questions. First we determine
when a compactly supported function has finite energy. We then construct
test functions for which the leading term in the energy comes from
variation in the direction normal to a supporting hyperplane.

\subsection{Finiteness of the regional energy}
Neither convexity nor a restriction on $\kappa$ is needed in the next
lemma. The condition on $\beta$ controls the inner integral when $x$
stays bounded and $y$ tends to infinity. The tail $\T_m$ controls the
outer integral when $x$ tends to infinity.

\begin{lemma}\label{lem:tail}
Let $\Omega\subsetneq\R^d$ be nonempty and open.
\begin{enumerate}
\item If $0\le\beta<sp$, then for every nonzero $u\in C_c^\infty(\Omega)$,
\[
 \E_m[u]<\infty \quad\Longleftrightarrow\quad \T_m<\infty.
\]
\item If $\beta\ge sp$, then for every nonzero $u\in C_c^\infty(\Omega)$,
\[
 \E_m[u]<\infty \quad\Longrightarrow\quad \T_m<\infty.
\]
\item If $0\le\beta<sp$ and $\T_m<\infty$, then for every compactly
supported Lipschitz function $u$ in $\Omega$ there exists a sequence
$(u_j)_{j\ge1}\subset C_c^\infty(\Omega)$ such that
\[
 \lim_{j\to\infty}
 \left(\E_m[u_j-u]^{1/q}+\W_m[u_j-u]^{1/q}\right)=0.
\]
\end{enumerate}
\end{lemma}
\begin{proof}
For a measurable function $v$ on $\Omega$, write
\[
 I_v(x)=\int_\Omega\frac{|v(x)-v(y)|^p w_1(\delta(y))}{|x-y|^{d+sp}}\dd y,
 \qquad
 \E_m[v]=\int_\Omega w_0(\delta(x))I_v(x)^{q/p}\dd x.
\]
\begin{enumerate}
\item \textit{Equivalence for $0\le\beta<sp$.}
Let $0\ne u\in C_c^\infty(\Omega)$. Choose $R\ge1$ with
$\supp u\subset B_R$ and fix $z_0\in\partial\Omega$. We treat
$\Omega\setminus B_{2R}$ and $\Omega\cap B_{2R}$ separately.

\emph{Necessity.} Suppose $\E_m[u]<\infty$. Since $w_1(\delta)$
is positive and bounded on $\supp u$, we have
\[
 0<\int_\Omega |u(y)|^p w_1(\delta(y))\dd y<\infty.
\]
If $x\in\Omega$ and $|x|\ge2R$, then $u(x)=0$ and
$|x|/2\le |x-y|\le 3|x|/2$ on $\supp u$. Hence
\begin{equation}\label{eq:tail}
 \left(\frac{2}{3|x|}\right)^{d+sp}
 \int_\Omega |u(y)|^p w_1(\delta(y))\dd y
 \le I_u(x)\le
 \left(\frac{2}{|x|}\right)^{d+sp}
 \int_\Omega |u(y)|^p w_1(\delta(y))\dd y .
\end{equation}
Raising the lower bound to the power $q/p$ and using
$\gamma=(d+sp)q/p$, we obtain
\[
 \int_{\Omega\setminus B_{2R}}\frac{w_0(\delta(x))}{(1+|x|)^\gamma}\dd x
 \le C\int_{\Omega\setminus B_{2R}}w_0(\delta(x))I_u(x)^{q/p}\dd x
 \le C\E_m[u]<\infty.
\]
On $\Omega\cap B_{2R}$,
$\delta(x)\le |x-z_0|\le 2R+|z_0|$, so
$w_0(\delta(x))\le\|m_0\|_\infty(2R+|z_0|)^\alpha$.
Thus the contribution of $\Omega\cap B_{2R}$ to $\T_m$ is finite
as well.

\emph{Sufficiency.} Suppose $\T_m<\infty$. The zero extension of $u$
is bounded and globally Lipschitz, so
\[
 |u(x)-u(y)|^p
 \le \min\big\{\|\nabla u\|_\infty^p |x-y|^p,\,2^p\|u\|_\infty^p\big\}
 \le C\min\{|x-y|^p,1\}.
\]
For $x\in\Omega\cap B_{2R}$ and $y\in\Omega$, the Lipschitz property of
$\delta$ and the boundedness of $m_1$ give
\[
 \delta(y)\le\delta(x)+|x-y|\le 2R+|z_0|+|x-y|,
 \qquad
 w_1(\delta(y))\le C(1+|x-y|)^\beta.
\]
Using polar coordinates centered at $x$ and splitting at $r=1$, we get
\begin{align*}
 I_u(x)
 &\le C\int_{\R^d}
 \frac{\min\{|x-y|^p,1\}(1+|x-y|)^\beta}{|x-y|^{d+sp}}\dd y\\
 &= C|\Sph^{d-1}|\int_0^\infty
 \frac{\min\{r^p,1\}(1+r)^\beta}{r^{d+sp}}\,r^{d-1}\dd r\\
 &\le C\left(\int_0^1 r^{p-sp-1}\dd r
            +\int_1^\infty r^{\beta-sp-1}\dd r\right)
 = C\left(\frac{1}{p(1-s)}+\frac{1}{sp-\beta}\right)<\infty.
\end{align*}
The bound is uniform in $x\in\Omega\cap B_{2R}$. Since $w_0(\delta)$
is bounded there,
\[
 \int_{\Omega\cap B_{2R}} w_0(\delta(x))I_u(x)^{q/p}\dd x
 \le C|\Omega\cap B_{2R}|\le C|B_{2R}|.
\]
For $|x|\ge2R$, we have $1+|x|\le 3|x|/2$. The upper bound in
\eqref{eq:tail} therefore yields
\begin{align*}
 \int_{\Omega\setminus B_{2R}} w_0(\delta(x))I_u(x)^{q/p}\dd x
 &\le C\int_{\Omega\setminus B_{2R}}
 \frac{w_0(\delta(x))}{|x|^\gamma}\dd x\\
 &\le C\int_{\Omega\setminus B_{2R}}
 \frac{w_0(\delta(x))}{(1+|x|)^\gamma}\dd x
 \le C\T_m.
\end{align*}
Adding the two estimates gives $\E_m[u]\le C|B_{2R}|+C\T_m<\infty$.

\item \textit{Necessity for $\beta\ge sp$.}
Let $0\ne u\in C_c^\infty(\Omega)$ with $\E_m[u]<\infty$.
The lower bound in \eqref{eq:tail} holds for every $\beta\ge0$,
since it involves $w_1(\delta)$ only on $\supp u$.
The necessity argument in part~1 therefore gives $\T_m<\infty$.
Only the integral of $r^{\beta-sp-1}$ at infinity in the sufficiency
argument required $\beta<sp$.

\item \textit{Smooth approximation for $0\le\beta<sp$ and $\T_m<\infty$.}
Let $u$ be Lipschitz with compact support in $\Omega$. The estimates
in part~1 use only boundedness, compact support and a global Lipschitz
bound for the zero extension. We verify that the mollified functions
satisfy these estimates uniformly. If $u=0$, take $u_j=0$. Otherwise, set
\[
 K=\supp u,\qquad r_0=\dist(K,\Omega^c)>0,\qquad
 \widetilde u(x)=
 \begin{cases}
  u(x),&x\in\Omega,\\
  0,&x\notin\Omega.
 \end{cases}
\]
For $x\in K$ and $y\notin\Omega$ we have $|x-y|\ge r_0$. Thus
\[
 L_u:=\operatorname{Lip}(\widetilde u)
 \le\max\{\operatorname{Lip}(u),\,\|u\|_\infty/r_0\}<\infty.
\]
Take $0\le\varphi\in C_c^\infty(B_1)$ with $\int_{B_1}\varphi(z)\dd z=1$.
For $\eps_j\downarrow0$ with $0<\eps_j<\min\{1,r_0/2\}$, set
\[
 \varphi_{\eps_j}(x)=\eps_j^{-d}\varphi(x/\eps_j),\qquad
 u_j(x)=(\varphi_{\eps_j}*\widetilde u)(x)
 =\int_{B_1}\varphi(z)\widetilde u(x-\eps_j z)\dd z.
\]
Since $\supp\varphi_{\eps_j}\subset B_{\eps_j}$, we have
\[
 \supp u_j\subset K_*:=\{x\in\R^d:\dist(x,K)\le r_0/2\}\Subset\Omega,
 \qquad u_j\in C_c^\infty(\Omega).
\]
The convolution formula gives
\begin{align*}
 |u_j(x)-u_j(y)|
 &\le\int_{B_1}\varphi(z)L_u|x-y|\dd z=L_u|x-y|,\\
 |u_j(x)-\widetilde u(x)|
 &\le L_u\eps_j\int_{B_1}|z|\varphi(z)\dd z\le L_u\eps_j.
\end{align*}
Consequently, $v_j=u_j-\widetilde u$ satisfies
\[
 \|v_j\|_\infty\le L_u\eps_j,\qquad
 |v_j(x)-v_j(y)|\le 2L_u\min\{|x-y|,\eps_j\}.
\]
Since $h(\delta)$ is bounded on $K_*$, we obtain
\[
 \W_m[u_j-u]=\int_{K_*}|v_j(x)|^q h(\delta(x))\dd x
 \le (L_u\eps_j)^q\int_{K_*}h(\delta(x))\dd x\longrightarrow0.
\]

To prove energy convergence, choose $R\ge1$ with $K_*\subset B_R$.
For $x\in\Omega\cap B_{2R}$, polar coordinates as in part~1 give
\[
 I_{v_j}(x)\le C\int_0^\infty
 \frac{\min\{r,\eps_j\}^p(1+r)^\beta}{r^{1+sp}}\dd r
 \longrightarrow0
\]
by dominated convergence. Indeed, replacing $\eps_j$ by $1$ gives
the integrable majorant from part~1. For $x\in\Omega\setminus B_{2R}$,
we have $v_j(x)=0$ and $|x-y|\ge |x|/2$ for $y\in K_*$. Hence
\[
 I_{v_j}(x)\le \left(\frac{2}{|x|}\right)^{d+sp}
 (L_u\eps_j)^p\int_{K_*}w_1(\delta(y))\dd y\longrightarrow0.
\]
Together these estimates give, with $C_R$ independent of $j$,
\[
 0\le w_0(\delta(x))I_{v_j}(x)^{q/p}
 \le C_R\,\frac{w_0(\delta(x))}{(1+|x|)^\gamma}.
\]
Since $C_R\T_m<\infty$, dominated convergence in $x$ gives
\[
 \E_m[u_j-u]=\int_\Omega w_0(\delta(x))I_{v_j}(x)^{q/p}\dd x
 \longrightarrow0.
\]
Together with the convergence in $\W_m^{1/q}$, this proves part~3.\qedhere
\end{enumerate}
\end{proof}

\noindent\emph{The half-space tail.}
Since $\delta_H(x)=x_d$ for $x\in H$, polar coordinates give
\[
 \T_\alpha(H)=\int_H\frac{x_d^\alpha}{(1+|x|)^\gamma}\dd x
 =\left(\int_{\{\omega_d>0\}}\omega_d^\alpha\dd\omega\right)
 \int_0^\infty\frac{r^{d-1+\alpha}}{(1+r)^\gamma}\dd r.
\]
For $\alpha\ge0$, the angular integral is finite and positive. The radial
integrand is integrable near zero and is asymptotic to $r^{d-1+\alpha-\gamma}$
at infinity. Hence, by \eqref{eq:parameters},
\[
 \T_\alpha(H)<\infty
 \quad\Longleftrightarrow\quad \gamma>d+\alpha
 \quad\Longleftrightarrow\quad
 s>d\left(\frac1q-\frac1p\right)+\frac{\alpha}{q}.
\]
This is the second condition in \eqref{eq:half-range}.
At $\gamma=d+\alpha$ the radial integral diverges logarithmically.

The outer multiplier can change this conclusion. In the example
following \eqref{eq:half-range}, take $m_0(t)=(1+t)^{-1}$. Writing
$x=(z,t)\in\R^2\times(0,\infty)$ and scaling $z$ by $1+t$ gives
\[
 \T_m=\int_0^\infty\frac{1}{1+t}
 \int_{\R^2}\frac{\dd z}{(1+|(z,t)|)^3}\dd t
 \le C\int_0^\infty\frac{\dd t}{(1+t)^2}<\infty.
\]

\subsection{A sequence on the half-line}

For the rest of this section assume $\kappa\ge1$. The following identities
explain why the integrals at infinity in the next proof converge.
\[
 sp-\beta=\frac{p}{q}(\kappa+\alpha)>0,\qquad
 p\eta+\beta-sp=-\frac{p}{q}(1+\alpha)<0,\qquad
 (1+sp)\frac qp-1-\alpha=\kappa-1+(1+\beta)\frac qp>0.
\]
For a measurable function $f$ on $(0,\infty)$, set
\begin{align*}
 E_1[f]&=\int_0^\infty t^\alpha
 \left(\int_0^\infty\frac{|f(t)-f(v)|^p v^\beta}{|t-v|^{1+sp}}\dd v
 \right)^{q/p}\dd t,\\
 W_1[f]&=\int_0^\infty |f(t)|^q t^{-\kappa}\dd t.
\end{align*}
The same family of cutoffs works both for $\kappa>1$ and for
$\kappa=1$. In the latter case the main term of the energy vanishes.

\begin{lemma}\label{lem:power}
For any $a>0$ there are nonnegative $f_\eps\in C_c^\infty((0,a))$,
uniformly bounded for fixed $a$, such that
\begin{equation}\label{eq:power}
 W_1[f_\eps]=\log(1/\eps)+O(1),\qquad
 E_1[f_\eps]=J_{\alpha,\beta}^{q/p}\log(1/\eps)+O(1)
 \quad(\eps\downarrow0).
\end{equation}
\end{lemma}

\begin{proof}
The relation $q\eta-\kappa=-1$ singles out $t^\eta$ as the power
whose contribution to $W_1$ is logarithmic. Choose smooth functions
$0\le\chi,\zeta\le1$ on $[0,\infty)$ with $\chi=1$ on $[0,1]$,
$\chi=0$ on $[2,\infty)$ and $\zeta=1-\chi$. For $0<\eps<1/16$ set
\[
 f_\eps(t)=t^\eta\chi(t)\zeta(t/\eps).
\]
We will rescale the support at the end. On $[2\eps,1]$ we have
$f_\eps(t)=t^\eta$. The integrals of $1/t$ over the transition
intervals $[\eps,2\eps]$ and $[1,2]$ are both $\log 2$. Hence
\[
 W_1[f_\eps]=\int_{2\eps}^1\frac{\dd t}{t}+O(1)=\log(1/\eps)+O(1).
\]
For the power function $t\mapsto t^\eta$, the substitution $v=tr$ gives
\begin{equation}\label{eq:purepower}
 \int_0^\infty\frac{|t^\eta-v^\eta|^p v^\beta}{|t-v|^{1+sp}}\dd v
     =J_{\alpha,\beta}\,t^{p\eta+\beta-sp}.
\end{equation}
For $\eta=0$ both sides vanish.

To compare the energy of the cutoff with \eqref{eq:purepower}, let
\[
 I_\eps(t)=\int_0^\infty
 \frac{|f_\eps(t)-f_\eps(v)|^p v^\beta}{|t-v|^{1+sp}}\dd v.
\]

\noindent\emph{The main interval $4\eps<t<1/2$.}
Here $f_\eps(t)=t^\eta$. The integrands in $I_\eps(t)$ and
\eqref{eq:purepower} therefore agree for $2\eps\le v\le1$.
For $0<v<2\eps$, the inequality $\eta\ge0$ gives
\[
 |t-v|\ge\frac{t}{2},\qquad 0\le f_\eps(v)\le v^\eta\le t^\eta,
\]
whereas for $v>1$ we have
\[
 |t-v|\ge\frac{v}{2},\qquad 0\le f_\eps(v)\le v^\eta,\qquad t^\eta\le v^\eta.
\]
Since $\beta\ge0$ and $p\eta+\beta<sp$, these bounds give, for some $C$ independent of $t$ and $\eps$,
\begin{align*}
 \big|I_\eps(t)-J_{\alpha,\beta}\,t^{p\eta+\beta-sp}\big|
 &\le C t^{p\eta-1-sp}\int_0^{2\eps}v^\beta\dd v
    +C\int_1^\infty v^{p\eta+\beta-1-sp}\dd v\\
 &\le C t^{p\eta-1-sp}\eps^{1+\beta}+C\\
 &= C t^{p\eta+\beta-sp}(\eps/t)^{1+\beta}+C.
\end{align*}
Since $0<q/p\le1$, we have $|X^{q/p}-Y^{q/p}|\le|X-Y|^{q/p}$
for $X,Y\ge0$. Using $\alpha+(p\eta+\beta-sp)q/p=-1$, we obtain
\[
 \left|t^\alpha I_\eps(t)^{q/p}-J_{\alpha,\beta}^{q/p} t^{-1}\right|
 \le C t^{-1}(\eps/t)^{(1+\beta)q/p}+C t^\alpha.
\]
The first error term has uniformly bounded integral by the substitution
$t=\eps x$, since $(1+\beta)q/p>0$. The second is integrable at zero.
Consequently,
\[
 \int_{4\eps}^{1/2} t^\alpha I_\eps(t)^{q/p}\dd t
 =J_{\alpha,\beta}^{q/p}\log(1/\eps)+O(1).
\]
It remains to bound the contributions from the two complementary intervals.

\smallskip\noindent\emph{The interval $0<t<4\eps$.}
Set $t=\eps x$, $v=\eps y$ and
$g_\eps(y)=\eps^{-\eta}f_\eps(\eps y)=y^\eta\chi(\eps y)\zeta(y)$.
On $[0,8]$, $\chi(\eps y)=1$ since $\eps<1/16$, and
$g_\eps(y)=y^\eta\zeta(y)$ is Lipschitz because $\zeta=0$ on $[0,1]$.
For $0<x<4$ and $y>8$, we have $|x-y|\ge y/2$ and
$|g_\eps(x)-g_\eps(y)|\le y^\eta$. Hence
\begin{align*}
 I_\eps(\eps x)
 &=\eps^{p\eta+\beta-sp}\int_0^\infty
 \frac{|g_\eps(x)-g_\eps(y)|^p y^\beta}{|x-y|^{1+sp}}\dd y\\
 &\le C\eps^{p\eta+\beta-sp}
 \left(\int_0^8 r^{p-1-sp}\dd r+
 \int_8^\infty y^{p\eta+\beta-1-sp}\dd y\right)
 \le C\eps^{p\eta+\beta-sp},
\end{align*}
uniformly in $x$ and $\eps$, since $p-sp>0$ and $p\eta+\beta<sp$. It follows that
\[
 \int_0^{4\eps}t^\alpha I_\eps(t)^{q/p}\dd t
 \le C\eps^{1+\alpha+(p\eta+\beta-sp)q/p}=C.
\]

\noindent\emph{The interval $t\ge1/2$.}
For $1/2\le t\le4$, we have $|t-v|\ge1/4$ if $v<1/4$ and $|t-v|\ge v/2$
if $v>8$. On $[1/4,8]$ the functions $f_\eps(v)=v^\eta\chi(v)$ have
a common Lipschitz bound. Splitting the integral into these three ranges gives
\[
 I_\eps(t)\le C\left(\int_0^{1/4}v^\beta\dd v
 +\int_{1/4}^8|t-v|^{p-1-sp}\dd v
 +\int_8^\infty v^{\beta-1-sp}\dd v\right)\le C.
\]
For $t>4$, we have $|t-v|\ge t/2$ on $\supp f_\eps\subset[0,2]$, so
$I_\eps(t)\le Ct^{-1-sp}$. Thus
\[
 \int_{1/2}^\infty t^\alpha I_\eps(t)^{q/p}\dd t
 \le C+C\int_4^\infty t^{\alpha-(1+sp)q/p}\dd t\le C,
\]
since $(1+sp)q/p>1+\alpha$. Adding the three contributions proves
\eqref{eq:power} for the chosen cutoffs, including the case $\eta=0$.

Finally, put $c=a/3$ and replace $f_\eps(t)$ by $c^\eta f_\eps(t/c)$.
Both $W_1$ and $E_1$ are multiplied by $c^{1+q\eta-\kappa}=1$.
The new functions are supported in $[c\eps,2c]\subset(0,a)$ and bounded
by $(2c)^\eta$ independently of $\eps$.
\end{proof}

\subsection{A boundary graph with small slope}\label{sec:boundary-graph}

We next construct a region in which the vertical coordinate above the
boundary can serve as the variable in Lemma~\ref{lem:power}.
Let $\Omega\subsetneq\R^d$ be nonempty, open and convex, with $d\ge2$.
Choose $x_0\in\Omega$ and a nearest boundary point $P$, and set
$R=|x_0-P|$. By the supporting hyperplane theorem, $\Omega$ has a
supporting hyperplane at $P$. Since it also supports the ball $B(x_0,R)$
there, it is perpendicular to $x_0-P$. After applying the rigid motion
$x\mapsto Q(x-P)$, where $Q$ is a rotation with $Q(x_0-P)=Re_d$, we have
\[
 P=0,\qquad x_0=Re_d,\qquad B(Re_d,R)\subset\Omega\subset H.
\]

Write $x=(z,x_d)\in\R^{d-1}\times\R$. For $z$ in the projection of
$\Omega$ onto $\R^{d-1}$, define
\[
 g(z):=\inf\{x_d\in\R:(z,x_d)\in\Omega\}.
\]
Each vertical section is an open interval in $(0,\infty)$, so
$(z,g(z))\in\partial\Omega$. The projection is open and convex. It
contains $\{|z|<R\}$ because $(z,R)\in B(Re_d,R)$ whenever $|z|<R$.
To see that $g$ is convex, take two points of $\Omega$ above $z$ and $w$.
Their convex combinations lie in $\Omega$. Letting their heights decrease
to $g(z)$ and $g(w)$ gives the convexity inequality for $g$.

Fix $0<r<R/4$ and $0<b<R/2$, and set
\[
 D:=\{z\in\R^{d-1}:|z|<r\},\qquad \ell:=\frac{4r}{R}.
\]
Define the map $\Phi$ and its image $U$ by
\begin{align*}
 \Phi(z,t)&:=(z,g(z)+t),\qquad (z,t)\in D\times(0,b),\\
 U&:=\Phi(D\times(0,b))
 =\{(z,x_d):z\in D,\ g(z)<x_d<g(z)+b\}.
\end{align*}

\begin{lemma}\label{lem:graph}
We have $\operatorname{Lip}(g|_D)\le\ell$, and $U$ is an open subset
of $\Omega$. The bijection $\Phi:D\times(0,b)\to U$ preserves Lebesgue
measure. For $X=(z,t)$ and $Y=(w,v)$ in $D\times(0,b)$,
\begin{equation}\label{eq:distortion}
 \delta(\Phi(z,t))\le t,\qquad
 |X-Y|\le(1+\ell)|\Phi(X)-\Phi(Y)|.
\end{equation}
\end{lemma}
\begin{proof}
The interior ball bounds the height of the graph on the larger disk
$\{|z|<2r\}$. Indeed, $B(Re_d,R)\subset\Omega\subset H$ gives
\[
 0\le g(z)\le R-\sqrt{R^2-|z|^2}
 =\frac{|z|^2}{R+\sqrt{R^2-|z|^2}}\le\frac{4r^2}{R}.
\]
To bound a secant slope in $D$, extend the secant by a distance $r$.
For distinct $z,w\in D$, put $e=(w-z)/|w-z|$. Then $|w+re|<2r$ and
\[
 w=\frac{r}{r+|w-z|}z
 +\frac{|w-z|}{r+|w-z|}(w+re).
\]
By convexity of $g$,
\[
 g(w)\le
 \frac{r}{r+|w-z|}g(z)
 +\frac{|w-z|}{r+|w-z|}g(w+re).
\]
Rearranging and using $0\le g(w),g(w+re)\le 4r^2/R$, we obtain
\[
 \frac{g(w)-g(z)}{|w-z|}
 \le\frac{g(w+re)-g(w)}{r}\le\frac{4r}{R}=\ell.
\]
Interchanging $z$ and $w$ proves the Lipschitz bound.

Continuity of $g$ on $D$ makes $U$ open. For $z\in D$, we have
$|z|<r<R$, so $(z,R)\in B(Re_d,R)\subset\Omega$. Since $r<R/4$ and
$b<R/2$, we also have
\[
 g(z)+b\le\frac{4r^2}{R}+b<\frac{3R}{4}<R.
\]
The vertical section of $\Omega$ at $z$ is an interval with lower
endpoint $g(z)$ and contains $R$. It follows that
\[
 \{(z,x_d):g(z)<x_d<g(z)+b\}\subset\Omega.
\]
Hence $U\subset\Omega$.

For every nonnegative measurable $F$ on $U$, Tonelli's theorem and
the translation $x_d=g(z)+t$ on each vertical line give
\[
 \int_U F(x)\dd x
 =\int_D\int_{g(z)}^{g(z)+b}F(z,x_d)\dd x_d\dd z
 =\int_D\int_0^b F(\Phi(z,t))\dd t\dd z.
\]
Finally, since $(z,g(z))\in\partial\Omega$, we have
\[
 \delta(\Phi(z,t))\le|\Phi(z,t)-(z,g(z))|=t.
\]
For $X=(z,t)$ and $Y=(w,v)$, we have
\[
 \Phi(X)=(z,g(z)+t)=X+g(z)e_d,\qquad
 \Phi(Y)=(w,g(w)+v)=Y+g(w)e_d.
\]
Subtracting these identities gives
\[
 X-Y=\Phi(X)-\Phi(Y)-(g(z)-g(w))e_d.
\]
Moreover,
\[
 |\Phi(X)-\Phi(Y)|^2
 =|z-w|^2+|g(z)-g(w)+t-v|^2
 \ge |z-w|^2,
\]
so $|z-w|\le|\Phi(X)-\Phi(Y)|$. The triangle inequality and
$\operatorname{Lip}(g|_D)\le\ell$ now yield
\begin{align*}
 |X-Y|&\le|\Phi(X)-\Phi(Y)|+|g(z)-g(w)|\\
 &\le|\Phi(X)-\Phi(Y)|+\ell|z-w|\\
 &\le(1+\ell)|\Phi(X)-\Phi(Y)|.\qedhere
\end{align*}
\end{proof}

\subsection{The upper bound for the quotient}

\begin{proof}[Proof of sharpness for $\kappa\ge1$ in
Theorems~\ref{thm:main} and~\ref{thm:mult}]
Assume $\T_m<\infty$. The limits $c_i=m_i(0+)$ exist and belong to
$(0,\infty)$ by boundedness, positivity and monotonicity. We will hold
the boundary region $U$ fixed while $\eps\downarrow0$ and only then
shrink $U$.

\smallskip\noindent\emph{Test functions and the denominator.}
For $d\ge2$, use Section~\ref{sec:boundary-graph} and choose
$0\ne\psi\in C_c^\infty(D)$.
For $d=1$, place a finite endpoint at the origin and orient the interval
to the right. Choose $b>0$ with $(0,2b)\subset\Omega$ and set
$U=(0,b)$, $\Phi(t)=t$ and $\ell=0$. Then $\delta(t)=t$ on $U$.
In this case we omit the tangential variables and use counting measure
on $D=\R^0=\{0\}$. Setting $\psi(0)=1$, we obtain
\[
 \|\psi\|_q^q
 =\int_{\R^0}|\psi(z)|^q\dd z
 =|\psi(0)|^q=1.
\]

Take $f_\eps$ from Lemma~\ref{lem:power} with $a=b/2$ and define
\begin{equation}\label{eq:test}
 u_\eps(\Phi(z,t))=\psi(z)f_\eps(t)\quad\text{in }U,\qquad
 u_\eps=0\quad\text{on }\Omega\setminus U .
\end{equation}

For fixed $\eps$, the product $\psi(z)f_\eps(t)$ has compact support
in $D\times(0,b)$. By \eqref{eq:distortion}, $\Phi^{-1}$ is Lipschitz,
so $u_\eps$ is Lipschitz on $U$ and has compact support there. Its
extension by zero is therefore Lipschitz on $\Omega$. Part~3 of
Lemma~\ref{lem:tail} and the triangle inequality for the two norms
show that the quotient of $u_\eps$ is a limit of quotients of smooth
test functions. In particular, $C_{*,m}(\Omega)\le
\E_m[u_\eps]/\W_m[u_\eps]$ for all sufficiently small $\eps$.

Since $\supp f_\eps\subset(0,b/2)$, \eqref{eq:distortion} gives
\[
 \delta(\Phi(z,t))\le t\le b/2
 \qquad\text{on }\supp\psi\times\supp f_\eps.
\]
As $m_0$ and $m_1$ are nonincreasing and $\kappa\ge1$, we obtain
\[
 h(\delta(\Phi(z,t)))\ge h(t)
 \ge t^{-\kappa}m_0(b/2)m_1(b/2)^{q/p}.
\]
Since $\Phi$ preserves Lebesgue measure, it follows that
\begin{equation}\label{eq:denom}
\begin{aligned}
 \W_m[u_\eps]
 &=\int_D\int_0^{b/2}|\psi(z)|^q|f_\eps(t)|^q
 h(\delta(\Phi(z,t)))\dd t\dd z\\
 &\ge m_0(b/2)m_1(b/2)^{q/p}
 \int_D|\psi(z)|^q\dd z
 \int_0^{b/2}|f_\eps(t)|^q t^{-\kappa}\dd t\\
 &=m_0(b/2)m_1(b/2)^{q/p}\|\psi\|_q^q W_1[f_\eps].
\end{aligned}
\end{equation}

\noindent\emph{Separating the two contributions inside $U$.}
Only the variation of $f_\eps$ in the vertical direction will contribute
to the leading term. To separate it from the variation of $\psi$, use
the mixed norm
\[
 \|G\|_{\rm mix}=\left[\int_\Omega w_0(\delta(x))
 \left(\int_\Omega\frac{|G(x,y)|^p w_1(\delta(y))}
 {|x-y|^{d+sp}}\dd y\right)^{q/p}\dd x\right]^{1/q}.
\]
On $U\times U$, with $x=\Phi(z,t)$ and $y=\Phi(w,v)$, write
\begin{align*}
 u_\eps(x)-u_\eps(y)
 &=\psi(z)(f_\eps(t)-f_\eps(v))
   + f_\eps(v)(\psi(z)-\psi(w))\\
 &=G_1(x,y)+G_2(x,y).
\end{align*}
Extend both $G_1$ and $G_2$ by zero outside $U\times U$. We estimate
the remaining pairs separately.

\smallskip\noindent\emph{The vertical difference.}
By $m_i\le c_i$, $\alpha,\beta\ge0$ and \eqref{eq:distortion}, we have
\[
 w_0(\delta(x))\le c_0t^\alpha,\qquad
 w_1(\delta(y))\le c_1v^\beta
\]
and, for $x\ne y$,
\[
 \frac{1}{|x-y|^{d+sp}}
 \le \frac{(1+\ell)^{d+sp}}
 {(|z-w|^2+|t-v|^2)^{(d+sp)/2}}.
\]
For $t\ne v$, we enlarge the domain of integration in $w$ from $D$ to
$\R^{d-1}$ and obtain
\begin{align*}
 \int_D\frac{\dd w}{(|z-w|^2+|t-v|^2)^{(d+sp)/2}}
 &\le\int_{\R^{d-1}}\frac{\dd w}{(|z-w|^2+|t-v|^2)^{(d+sp)/2}}\\
 &=A_{d,sp}|t-v|^{-1-sp}.
\end{align*}
For $d\ge2$, the last equality follows from the substitution
$w=z+|t-v|\xi$ and \eqref{eq:kernelmoment}. For $d=1$, it follows from
the counting measure convention and $A_{1,sp}=1$.

Since $\Phi$ preserves Lebesgue measure, we may substitute $y=\Phi(w,v)$
in the inner integral. Applying the preceding bounds and extending the
integration in $v$ from $(0,b)$ to $(0,\infty)$, we obtain
\[
 \int_U\frac{|G_1(x,y)|^p w_1(\delta(y))}{|x-y|^{d+sp}}\dd y \le c_1(1+\ell)^{d+sp}A_{d,sp}|\psi(z)|^p\int_0^\infty\frac{|f_\eps(t)-f_\eps(v)|^p v^\beta}{|t-v|^{1+sp}}\dd v.
\]
We raise both sides to the power $q/p$ and integrate against
$w_0(\delta(x))\dd x$ over $U$. Substituting $x=\Phi(z,t)$, extending
the integration in $t$ to $(0,\infty)$ and recalling that
$\gamma=(d+sp)q/p$, we obtain
\begin{equation}\label{eq:principal}
\begin{aligned}
 \|G_1\|_{\rm mix}^q &\le c_0c_1^{q/p}(1+\ell)^\gamma A_{d,sp}^{q/p}\|\psi\|_q^q\int_0^\infty t^\alpha\left(\int_0^\infty\frac{|f_\eps(t)-f_\eps(v)|^p v^\beta}{|t-v|^{1+sp}}\dd v\right)^{q/p}\dd t\\
 &=c_0c_1^{q/p}(1+\ell)^\gamma A_{d,sp}^{q/p}\|\psi\|_q^q E_1[f_\eps].
\end{aligned}
\end{equation}

\noindent\emph{The tangential difference.}
The Lipschitz bound for $\psi$ and the uniform bound for $f_\eps$ give
$|G_2(x,y)|\le C|z-w|\le C|x-y|$ on $U\times U$. In dimension one,
$G_2\equiv0$. Both weights are bounded on $U$, so polar coordinates give
\[
 \|G_2\|_{\rm mix}^q
 \le C\int_U\left(\int_U |x-y|^{p-d-sp}\dd y\right)^{q/p}\dd x
 \le C|U|\left(\int_0^{\operatorname{diam}(U)}r^{p-sp-1}\dd r\right)^{q/p}
 \le C
\]
uniformly in $\eps$, since $p-sp>0$.

\noindent\emph{Pairs with one point outside $U$.}
As $\eps$ decreases, the supports may approach $\partial\Omega$ but
stay a fixed positive distance from $\Omega\setminus U$. Indeed, for
$d\ge2$, \eqref{eq:test} places every support in the compact set
\[
 K:=\{(z,x_d):z\in\supp\psi,\ g(z)\le x_d\le g(z)+b/2\}.
\]
The open set $\{(z,x_d):z\in D,\ x_d<g(z)+b\}$ contains $K$ and
intersects $\Omega$ precisely in $U$. Thus $K$ is disjoint from
$\overline{\Omega\setminus U}$. The same holds for $d=1$ with $K=[0,b/2]$.
By compactness,
\[
 \inf_{\eps}\dist(\supp u_\eps,\Omega\setminus U)>0.
\]
For $x\in\supp u_\eps$ and $y\in\Omega\setminus U$, the triangle
inequality, the boundedness of $U$ and this uniform separation give
\[
 1+|x|+|y|\le 1+2|x|+|x-y|\le C+|x-y|\le C|x-y|.
\]
The same bound holds with $x$ and $y$ interchanged.
Since $0\in\partial\Omega$, we have $w_1(\delta(y))\le c_1(1+|y|)^\beta$.
If $x\in U$, the integral below vanishes unless $x\in\supp u_\eps$.
In the latter case the separation estimate and $\beta<sp$ give
\[
 \int_{\Omega\setminus U}
 \frac{|u_\eps(x)|^p w_1(\delta(y))}{|x-y|^{d+sp}}\dd y
 \le C\int_{\R^d}\frac{\dd y}{(1+|y|)^{d+sp-\beta}}\le C.
\]
For $x\in\Omega\setminus U$, the same distance estimate gives
\[
 \int_U\frac{|u_\eps(y)|^p w_1(\delta(y))}{|x-y|^{d+sp}}\dd y
 \le \frac{C}{(1+|x|)^{d+sp}}\int_U w_1(\delta(y))\dd y
 \le C(1+|x|)^{-d-sp}.
\]
The first bound contributes at most $C\int_U w_0(\delta(x))\dd x<\infty$
to the $q$th power of the mixed norm. Raising the second bound to the
power $q/p$ and integrating against $w_0(\delta(x))\dd x$ gives at most
$C\T_m$. The constants may depend on $U$ and $\psi$, but are independent
of $\eps$.

\smallskip\noindent\emph{Passing to the limit.}
The triangle inequality for the mixed norm and \eqref{eq:principal} give
\[
 \E_m[u_\eps]^{1/q}
 \le \|G_1\|_{\rm mix}+C
 \le c_0^{1/q}c_1^{1/p}(1+\ell)^{\gamma/q}A_{d,sp}^{1/p}
 \|\psi\|_q E_1[f_\eps]^{1/q}+C.
\]
By \eqref{eq:power}, $W_1[f_\eps]\to\infty$ and
$E_1[f_\eps]/W_1[f_\eps]\to J_{\alpha,\beta}^{q/p}$.
In view of \eqref{eq:denom}, the term $C/\W_m[u_\eps]^{1/q}$ tends to zero.
Dividing by $\W_m[u_\eps]^{1/q}$ and taking the $q$th power, we obtain
\begin{equation}\label{eq:upper}
 \limsup_{\eps\downarrow0}\frac{\E_m[u_\eps]}{\W_m[u_\eps]}
 \le
 \frac{c_0c_1^{q/p}}{m_0(b/2)m_1(b/2)^{q/p}}
 (1+\ell)^\gamma (A_{d,sp}J_{\alpha,\beta})^{q/p} .
\end{equation}
The left-hand side bounds $C_{*,m}(\Omega)$ from above. If $\kappa=1$,
then $\eta=0$ and $J_{\alpha,\beta}=0$, so the best constant is zero
without any boundedness assumption on $\Omega$. If $\kappa>1$, first
let $b\downarrow0$. Since $m_i(b/2)\to c_i$, the ratio of multipliers
tends to one. For $d\ge2$ we then let $r\downarrow0$, so that $\ell\to0$.
For $d=1$ we already have $\ell=0$. This gives
$C_{*,m}(\Omega)\le (A_{d,sp}J_{\alpha,\beta})^{q/p}$, as required.
\end{proof}

\section{The threshold on bounded domains and the energy completion}
\label{sec:threshold}

\subsection{Below the threshold}

\begin{proof}[Completion of the proof of Theorems~\ref{thm:main} and~\ref{thm:mult}]
Let $\Omega$ be bounded and convex, and suppose $\kappa<1$.
We approximate the constant function $1$ by smooth functions that vanish
near the boundary. We will show that their energy tends to zero while
their Hardy integrals converge to a positive finite limit. Both limits
use the fact that
\[
 \delta^{-\sigma}\in L^1(\Omega)\qquad\text{for every }\sigma<1.
\]
For $d\ge2$ and $0<\sigma<1$, this follows from~\cite[Lemma~2.14]{CMMR},
since every bounded convex domain is Lipschitz and hence has Ahlfors
regular boundary. The case $d=1$ follows by direct integration on an
interval, and the case $\sigma\le0$ follows from boundedness.

The estimate near the boundary will involve an integral of
$r^{\beta'-sp-1}$ at infinity. We choose the exponent so that this
integral converges and the resulting outer weight is still integrable.
If $\beta<sp$, take $\beta'=\beta$. Otherwise choose $\beta'<sp$
sufficiently close to $sp$, since $sq-\alpha-\beta' q/p\to-\alpha<1$
as $\beta'\uparrow sp$. In either case
\[
 0\le\beta'\le\beta,\qquad \beta'<sp,\qquad
 \kappa'=sq-\alpha-\frac{\beta'q}{p}<1.
\]
Since $\Omega$ is bounded and $\beta'\le\beta$, we have
\[
 w_1(\delta(y))=\delta(y)^\beta m_1(\delta(y))\le \|m_1\|_\infty\operatorname{diam}(\Omega)^{\beta-\beta'}\delta(y)^{\beta'}\le C\delta(y)^{\beta'}.
\]

Choose $u_\eps\in C_c^\infty(\Omega)$ with $0\le u_\eps\le1$,
$u_\eps=0$ on $\{\delta\le\eps\}$, $u_\eps=1$ on $\{\delta\ge2\eps\}$,
and Lipschitz constant at most $C/\eps$. Our aim is to bound the inner
integral by $C\delta(x)^{\beta'-sp}$ uniformly in $\eps$. As in
Lemma~\ref{lem:tail}, write
\[
 I_{u_\eps}(x)=\int_\Omega
 \frac{|u_\eps(x)-u_\eps(y)|^p w_1(\delta(y))}{|x-y|^{d+sp}}\dd y.
\]

\noindent\emph{Points with $\delta(x)\le4\eps$.}
The Lipschitz bounds for $\delta$ and $u_\eps$ give
\[
 \delta(y)\le4\eps+|x-y|,\qquad
 |u_\eps(x)-u_\eps(y)|\le C\min\left\{1,\frac{|x-y|}{\eps}\right\}.
\]
Using polar coordinates and splitting the integral at $r=\eps$, we obtain
\begin{align*}
 I_{u_\eps}(x)
 &\le C\int_0^\infty
 \min\{1,r/\eps\}^p(4\eps+r)^{\beta'}r^{-1-sp}\dd r\\
 &\le C\eps^{\beta'-p}\int_0^\eps r^{p-sp-1}\dd r
 +C\int_\eps^\infty r^{\beta'-sp-1}\dd r\\
 &\le C\eps^{\beta'-sp}\le C\delta(x)^{\beta'-sp}.
\end{align*}
The integrals converge since $p-sp>0$ and $\beta'<sp$.
The last inequality follows from $\eps\ge\delta(x)/4$ and $\beta'-sp<0$.

\noindent\emph{Points with $\delta(x)>4\eps$.}
Here $u_\eps(x)=1$, so only $y$ in the boundary layer
$\{\delta<2\eps\}$ contribute. For these points,
\[
 \delta(y)<2\eps<\frac{\delta(x)}2,\qquad
 |x-y|\ge\delta(x)-\delta(y)>\frac{\delta(x)}2.
\]
Using $0\le u_\eps\le1$ and polar coordinates, we obtain
\begin{align*}
 I_{u_\eps}(x)
 &\le C\int_{\{y\in\Omega:\,\delta(y)<2\eps\}}
 \frac{\delta(y)^{\beta'}}{|x-y|^{d+sp}}\dd y\\
 &\le C\delta(x)^{\beta'}\int_{\delta(x)/2}^\infty r^{-1-sp}\dd r\\
 &\le C\delta(x)^{\beta'-sp}.
\end{align*}

For each fixed $x\in\Omega$, this second case applies as soon as
$\eps<\delta(x)/4$. Keeping the boundary layer in the integral gives
\[
 I_{u_\eps}(x)
 \le C\delta(x)^{\beta'-d-sp}
 \bigl|\{y\in\Omega:\delta(y)<2\eps\}\bigr|
 \longrightarrow0
 \qquad\text{as }\eps\downarrow0,
\]
since the boundary layers decrease to the empty set and $|\Omega|<\infty$.
This argument also covers $\beta'=0$.

\smallskip\noindent\emph{Convergence of the quotient.}
The uniform estimates in the two cases give
\begin{align*}
 0\le w_0(\delta(x))I_{u_\eps}(x)^{q/p}
 &\le C\delta(x)^{\alpha+(\beta'-sp)q/p}\\
 &=C\delta(x)^{-\kappa'}.
\end{align*}
Since $\kappa'<1$, we have $\delta^{-\kappa'}\in L^1(\Omega)$.
The dominated convergence theorem therefore yields
\[
 \E_m[u_\eps]\longrightarrow0\qquad\text{as }\eps\downarrow0.
\]
On the other hand, $0<h(\delta)\le C\delta^{-\kappa}\in L^1(\Omega)$
because $\kappa<1$. Since $0\le u_\eps\le1$ and $u_\eps(x)\to1$ for
each $x\in\Omega$, dominated convergence also gives
\[
 \W_m[u_\eps]\longrightarrow\int_\Omega h(\delta(x))\dd x\in(0,\infty).
\]
Thus $C_{*,m}(\Omega)=0$. Taking $m_0=m_1=1$ gives the same statement
for the power weights. Together with the lower bound in
Section~\ref{sec:lower}, the tail criterion in Lemma~\ref{lem:tail}
and the upper bound in Section~\ref{sec:sharp}, this completes both proofs.
\end{proof}

\subsection{The space obtained by completion}
Let $\Omega$ be convex, $\kappa>1$ and $\T_m<\infty$.
The triangle inequality for mixed norms and Theorem~\ref{thm:mult}
show that $\E_m^{1/q}$ is a norm on $C_c^\infty(\Omega)$.
We denote the completion in this norm by $\mathcal X_m$.

\begin{corollary}\label{cor:completion}
The natural inclusion
\[
 C_c^\infty(\Omega)\hookrightarrow L^q(\Omega,h(\delta)\dd x)
\]
extends uniquely to a continuous embedding
\[
 \mathcal X_m\hookrightarrow L^q(\Omega,h(\delta)\dd x).
\]
Moreover, for every $u\in\mathcal X_m$,
\begin{equation}\label{eq:completion}
 \|u\|_{L^q(\Omega,h(\delta)\dd x)}
 \le (D_{d,s,p,q}^{\alpha,\beta})^{-1/q}\E_m[u]^{1/q}.
\end{equation}
The constant in \eqref{eq:completion} is optimal, and equality holds if and only if $u=0$.
\end{corollary}
\begin{proof}
By Theorem~\ref{thm:mult}, every sequence $(u_j)\subset C_c^\infty(\Omega)$
that is Cauchy in $\E_m^{1/q}$ is also Cauchy in $L^q(\Omega,h(\delta)\dd x)$.
Completeness gives a limit $u$ in the latter space and hence a unique
continuous extension of the inclusion.

To check injectivity, we show that $u_j$ converges to this same $u$
in energy. Since $h(\delta)>0$, a subsequence $(u_{k_i})$ converges to
$u$ Lebesgue almost everywhere. For each fixed $j$, Fatou's lemma,
first in $y$ and then in $x$, gives
\[
 \E_m[u_j-u]\le\liminf_{i\to\infty}\E_m[u_j-u_{k_i}]
 \le\sup_{k\ge j}\E_m[u_j-u_k]\longrightarrow0
\]
as $j\to\infty$. In particular, a zero weighted limit represents the
zero element of $\mathcal X_m$. Moreover, the norm in the completion
agrees with $\E_m[u]^{1/q}$ computed from the integral \eqref{eq:Em}.
Passing to the limit gives \eqref{eq:completion}. The constant is
optimal already on $C_c^\infty(\Omega)$, and the strict inequality for
nonzero elements follows from Theorem~\ref{thm:mult}.
\end{proof}

\section{Directional distances on arbitrary open sets}\label{sec:directional}
\begingroup
\setlength{\abovedisplayskip}{6pt plus 2pt minus 5pt}
\setlength{\belowdisplayskip}{6pt plus 2pt minus 5pt}

In this section $\alpha=\beta=0$, $m_0=m_1=1$ and $sq>1$. A line can
meet an open set in several disjoint intervals. On each interval we
use the distance to its nearest endpoint, which records how far one
can travel in either direction before leaving the set. After integrating
in $x$, we take the $L^{p/q}(\Sph^{d-1},\dd\omega/2)$ norm in the
direction $\omega$. The resulting inequality holds on arbitrary open
sets with finite tail and is sharp on each convex domain in this class.

Let $\Omega\subsetneq\R^d$ be a nonempty open set. For $x\in\Omega$ and
$\omega\in\Sph^{d-1}$, define the directional distance by
\begin{equation}\label{eq:directional-distance}
 d_{\omega,\Omega}(x)=\inf\{|t|:t\in\R,\ x+t\omega\notin\Omega\},
 \qquad \inf\varnothing=\infty.
\end{equation}
We adopt the convention $\infty^{-a}=0$ for $a>0$. Since
$B(x,\delta_\Omega(x))\subset\Omega$, we have
\[
 d_{\omega,\Omega}(x)\ge\delta_\Omega(x).
\]
For every $r>0$, closedness of $\Omega^c$ gives
\[
 \{(x,\omega):d_{\omega,\Omega}(x)>r\}
 =\{(x,\omega):x+t\omega\in\Omega\text{ for all }|t|\le r\}.
\]
A compact segment contained in $\Omega$ has positive distance from
$\Omega^c$, so this inclusion persists under small changes of $x$ and
$\omega$. The set on the right is therefore open. Thus
$(x,\omega)\mapsto d_{\omega,\Omega}(x)$ is lower semicontinuous and
jointly measurable.

\begin{theorem}\label{thm:general-directional}
Let $\Omega\subsetneq\R^d$ be nonempty and open. Suppose that
$1<q\le p<\infty$, $1/q<s<1$ and $\T_0(\Omega)<\infty$.
Then every $u\in C_c^\infty(\Omega)$ satisfies
\begin{align}\label{eq:general-directional}
 &\int_\Omega\left(\int_\Omega
       \frac{|u(x)-u(y)|^p}{|x-y|^{d+sp}}\dd y\right)^{q/p}\dd x\notag\\
 &\qquad\ge J_0^{q/p}
 \left[\frac12\int_{\Sph^{d-1}}\left(\int_\Omega
 \frac{|u(x)|^q}{d_{\omega,\Omega}(x)^{sq}}\dd x
 \right)^{p/q}\dd\omega\right]^{q/p}.
\end{align}
The coefficient $J_0^{q/p}$ is optimal for each such convex $\Omega$,
and hence also as a uniform coefficient for all such open sets.
\end{theorem}

\begin{proof}
We use $F_\omega$ from \eqref{eq:F} with $w_1=1$, so
\[
 F_\omega(x)=\int_{\{t:x+t\omega\in\Omega\}}
 \frac{|u(x)-u(x+t\omega)|^p}{|t|^{1+sp}}\dd t.
\]
Define
\[
 B_\omega[u]=\int_\Omega\frac{|u(x)|^q}{d_{\omega,\Omega}(x)^{sq}}\dd x,
 \qquad
 \D_\Omega[u]=\left(\frac12\int_{\Sph^{d-1}} B_\omega[u]^{p/q}
 \dd\omega\right)^{q/p}.
\]
Lemma~\ref{lem:tail} gives $\E_\Omega[u]<\infty$, and
$d_{\omega,\Omega}\ge\delta_\Omega$ gives
$B_\omega[u]\le\W_\Omega[u]<\infty$ uniformly in $\omega$.

\smallskip\noindent\emph{The estimate on each line.}
For a proper open interval $I$, possibly with an infinite endpoint,
$\rho_I(t)=\dist(t,\partial I)$ is concave and $1$-Lipschitz, with
$|\rho_I'|=1$ almost everywhere. Since $\kappa=sq>1$,
Lemma~\ref{lem:profile} gives
\begin{equation}\label{eq:interval-directional}
 \int_I\left(\int_I\frac{|f(t)-f(r)|^p}{|t-r|^{1+sp}}\dd r\right)^{q/p}\dd t
 \ge J_0^{q/p}\int_I\frac{|f(t)|^q}{\rho_I(t)^{sq}}\dd t,
 \qquad f\in C_c^\infty(I).
\end{equation}
For $I=\R$ the same statement holds with $\rho_I=\infty$, since its right side is zero.

Fix $\omega$ and write $x=z+t\omega$, where $z\in\omega^\perp$. Set
\[
 U_z=\{t:z+t\omega\in\Omega\},\qquad v_z(t)=u(z+t\omega).
\]
Write $U_z$ as the disjoint union of its interval components $I_{z,j}$.
Since $\supp u$ is compact in $\Omega$, the restriction of $v_z$ to
each component lies in $C_c^\infty(I_{z,j})$. The distance along the line to the
complement is the distance to the nearest finite endpoint of the
component, with value $\infty$ if there is no such endpoint. Thus
\[
 d_{\omega,\Omega}(z+t\omega)=\rho_{I_{z,j}}(t),\qquad t\in I_{z,j}.
\]
For $t\in I_{z,j}$, restrict the inner integral to $r\in I_{z,j}$.
This restriction is measurable in $(z,t,r)$, since it amounts to
requiring the closed segment joining $z+t\omega$ and $z+r\omega$ to
lie in $\Omega$. Thus we can sum \eqref{eq:interval-directional} over
the components and integrate in $z$ without choosing a measurable
numbering of the intervals. We obtain
\begin{align}\label{eq:general-line-estimate}
 \int_\Omega F_\omega(x)^{q/p}\dd x
 &=\int_{\omega^\perp}\sum_j\int_{I_{z,j}}
 \left(\int_{U_z}\frac{|v_z(t)-v_z(r)|^p}{|t-r|^{1+sp}}\dd r\right)^{q/p}\dd t\dd z\notag\\
 &\ge\int_{\omega^\perp}\sum_j\int_{I_{z,j}}
 \left(\int_{I_{z,j}}\frac{|v_z(t)-v_z(r)|^p}{|t-r|^{1+sp}}\dd r\right)^{q/p}\dd t\dd z\notag\\
 &\ge J_0^{q/p}\int_{\omega^\perp}\sum_j\int_{I_{z,j}}
 \frac{|v_z(t)|^q}{\rho_{I_{z,j}}(t)^{sq}}\dd t\dd z
 =J_0^{q/p}B_\omega[u].
\end{align}
In dimension one, integration over $\omega^\perp=\{0\}$ means evaluation at $z=0$.

\smallskip\noindent\emph{Combining the directions.}
The polar coordinate identity \eqref{eq:polar} holds on any open set.
Apply Minkowski's integral inequality to $F_\omega(x)^{q/p}$ with
exponent $p/q\ge1$ and measures $\dd x$ on $\Omega$ and $\dd\omega/2$
on $\Sph^{d-1}$. Using \eqref{eq:general-line-estimate} then gives
\begin{align}\label{eq:general-angular-minkowski}
 \E_\Omega[u]
 &=\int_\Omega
 \left(\frac12\int_{\Sph^{d-1}}F_\omega(x)\dd\omega\right)^{q/p}\dd x\notag\\
 &\ge\left[\frac12\int_{\Sph^{d-1}}
 \left(\int_\Omega F_\omega(x)^{q/p}\dd x\right)^{p/q}\dd\omega\right]^{q/p}\notag\\
 &\ge\left[\frac12\int_{\Sph^{d-1}}
 \bigl(J_0^{q/p}B_\omega[u]\bigr)^{p/q}\dd\omega\right]^{q/p}
 =J_0^{q/p}\D_\Omega[u].
\end{align}

\smallskip\noindent\emph{The half-space and the convex case.}
For $H$, the definition \eqref{eq:directional-distance} gives
\[
 d_{\omega,H}(x)=\inf\{|t|:x_d+t\omega_d\le0\}=
 \begin{cases}
  \displaystyle\frac{x_d}{|\omega_d|},&\omega_d\ne0,\\[6pt]
  \infty,&\omega_d=0.
 \end{cases}
\]
Hence $B_\omega[u]=|\omega_d|^{sq}\W_H[u]$. Raising to the power $p/q$
and using \eqref{eq:moment}, we find
\begin{equation}\label{eq:general-halfspace}
 \D_H[u]=A_{d,sp}^{q/p}\W_H[u].
\end{equation}
Thus on $H$ the directional inequality has the same right-hand side
as the sharp boundary-distance inequality. Since $\T_0(H)$ may be
infinite, we prove sharpness directly on the given convex domain
$\Omega$. If $d=1$, then $\D_\Omega[u]=\W_\Omega[u]$ on intervals and
Corollary~\ref{cor:unweighted} applies. For $d\ge2$, choose coordinates
as in Section~\ref{sec:boundary-graph}, so that $\Omega\subset H$.
In particular, $d_{\omega,\Omega}(x)\le d_{\omega,H}(x)$, and
$\D_\Omega[u]>0$ for each nonzero test function, by \eqref{eq:general-halfspace}
applied to its zero extension to $H$.

We use the test functions \eqref{eq:test} with $\alpha=\beta=0$.
To bound their directional denominator from below, we compare $\Omega$
with a supporting half-space at each $(z,g(z))$.

Since $g$ is finite and convex on the open projection of $\Omega$ onto
$\R^{d-1}$, for each $z\in D$ there exists a subgradient $\xi\in\R^{d-1}$
such that
\[
 g(w)\ge g(z)+\xi\cdot(w-z)
\]
for every $w$ in the projection of $\Omega$.
Taking $w=z+\tau\xi\in D$ for sufficiently small $\tau>0$ and using
Lemma~\ref{lem:graph}, we obtain
\[
 \tau|\xi|^2\le g(z+\tau\xi)-g(z)\le\ell\tau|\xi|,
\]
and hence $|\xi|\le\ell$.

For $(w,v)\in\Omega$, the vertical section at $w$ is an open interval
with lower endpoint $g(w)$. Hence
\[
 v>g(w)\ge g(z)+\xi\cdot(w-z).
\]
It follows that
\[
 \Omega\subset\{(w,v):v>g(z)+\xi\cdot(w-z)\}.
\]

Keep $z$ and its subgradient $\xi$ fixed. For $0<t<b$,
$\omega=(\omega',\omega_d)\in\Sph^{d-1}$ and $\lambda\in\R$, we have
\[
 \Phi(z,t)+\lambda\omega
 =(z+\lambda\omega',g(z)+t+\lambda\omega_d).
\]
This point belongs to the supporting half-space if and only if
\[
 g(z)+t+\lambda\omega_d>g(z)+\xi\cdot(\lambda\omega'),
 \qquad\text{or equivalently,}\qquad
 t+\lambda(\omega_d-\xi\cdot\omega')>0.
\]
Every point outside this half-space lies outside $\Omega$.
It follows from \eqref{eq:directional-distance} that
\[
\begin{aligned}
 d_{\omega,\Omega}(\Phi(z,t))
 &\le\inf\{|\lambda|:t+\lambda(\omega_d-\xi\cdot\omega')\le0\}\\
 &=
 \begin{cases}
  \displaystyle\frac{t}{|\omega_d-\xi\cdot\omega'|},
     &\omega_d\ne\xi\cdot\omega',\\[6pt]
  \infty,&\omega_d=\xi\cdot\omega'.
 \end{cases}
\end{aligned}
\]
The second case corresponds to a line parallel to the supporting
hyperplane. Taking reciprocals with $\infty^{-1}=0$ and using
$|\xi|\le\ell$ gives
\[
d_{\omega,\Omega}(\Phi(z,t))^{-1} \ge t^{-1}|\omega_d-\xi\cdot\omega'| \ge t^{-1}\bigl(|\omega_d|-|\xi||\omega'|\bigr)_+ \ge t^{-1}\bigl(|\omega_d|-\ell|\omega'|\bigr)_+.
\]
The last bound is independent of the choice of $\xi$. By
\eqref{eq:test} and the change of variables $x=\Phi(z,t)$,
\[
\begin{aligned}
 B_\omega[u_\eps]
 &=\int_D\int_0^b
 \frac{|\psi(z)|^q|f_\eps(t)|^q}{d_{\omega,\Omega}(\Phi(z,t))^{sq}}
 \dd t\dd z\\
 &\ge \bigl(|\omega_d|-\ell|\omega'|\bigr)_+^{sq}
 \int_D|\psi(z)|^q\dd z\int_0^b\frac{|f_\eps(t)|^q}{t^{sq}}\dd t\\
 &=\bigl(|\omega_d|-\ell|\omega'|\bigr)_+^{sq}
 \|\psi\|_q^q W_1[f_\eps].
\end{aligned}
\]
Set
\[
 A_\ell=\frac12\int_{\Sph^{d-1}}
 \bigl(|\omega_d|-\ell|\omega'|\bigr)_+^{sp}\dd\omega.
\]
The integrand is positive near $e_d$, so $A_\ell>0$. Since
$sq\cdot p/q=sp$, we have
\[
 \D_\Omega[u_\eps]
 =\left(\frac12\int_{\Sph^{d-1}} B_\omega[u_\eps]^{p/q}\dd\omega\right)^{q/p}
 \ge A_\ell^{q/p}\|\psi\|_q^q W_1[f_\eps].
\]

\smallskip\noindent\emph{Approximation and passage to the limit.}
Fix $\eps>0$ sufficiently small that $W_1[f_\eps]>0$. The preceding
bound gives $\D_\Omega[u_\eps]>0$. By part~3 of Lemma~\ref{lem:tail},
there is a sequence $(u_j)\subset C_c^\infty(\Omega)$ such that
\[
 \E_\Omega[u_j-u_\eps]^{1/q}+\W_\Omega[u_j-u_\eps]^{1/q}
 \longrightarrow0\qquad(j\to\infty).
\]
By the reverse triangle inequality for mixed norms and the bound
$d_{\omega,\Omega}\ge\delta_\Omega$, we have
\[
\begin{aligned}
 \bigl|\D_\Omega[u_j]^{1/q}-\D_\Omega[u_\eps]^{1/q}\bigr|
 &\le \D_\Omega[u_j-u_\eps]^{1/q}\\
 &\le \left(\frac{|\Sph^{d-1}|}{2}\right)^{1/p}
 \W_\Omega[u_j-u_\eps]^{1/q}\longrightarrow0.
\end{aligned}
\]
Since $\E_\Omega[u_j]\to\E_\Omega[u_\eps]$ as well, we conclude that
\[
 \frac{\E_\Omega[u_j]}{\D_\Omega[u_j]}
 \longrightarrow
 \frac{\E_\Omega[u_\eps]}{\D_\Omega[u_\eps]}
 \qquad(j\to\infty).
\]

By \eqref{eq:principal} and the estimates leading to \eqref{eq:upper}, we have
\[
 \E_\Omega[u_\eps]^{1/q}
 \le (1+\ell)^{\gamma/q}A_{d,sp}^{1/p}
 \|\psi\|_q E_1[f_\eps]^{1/q}+C,
\]
where $C$ is independent of $\eps$. By \eqref{eq:power}, $W_1[f_\eps]\to\infty$, so the lower
bound for $\D_\Omega[u_\eps]$ gives $C/\D_\Omega[u_\eps]^{1/q}\to0$.
Combining these estimates, we obtain
\[
\begin{aligned}
 \inf_{0\ne u\in C_c^\infty(\Omega)}
 \frac{\E_\Omega[u]}{\D_\Omega[u]}
 &\le\limsup_{\eps\downarrow0}
 \frac{\E_\Omega[u_\eps]}{\D_\Omega[u_\eps]}\\
 &\le (1+\ell)^\gamma
 \left(\frac{A_{d,sp}}{A_\ell}\right)^{q/p}
 \lim_{\eps\downarrow0}\frac{E_1[f_\eps]}{W_1[f_\eps]}\\
 &=(1+\ell)^\gamma
 \left(\frac{A_{d,sp}}{A_\ell}\right)^{q/p}J_0^{q/p}.
\end{aligned}
\]
Finally, as $r\downarrow0$, we have $\ell=4r/R\to0$. The integrand
defining $A_\ell$ increases to $|\omega_d|^{sp}$, so monotone convergence
and \eqref{eq:moment} give $A_\ell\to A_{d,sp}$. The upper bound
therefore tends to $J_0^{q/p}$, matching \eqref{eq:general-directional}.
\end{proof}
\Needspace{12\baselineskip}
\subsection{A directionally averaged distance}
For $\sigma>0$, extend the spherical-moment notation by
\begin{equation}\label{eq:general-moment}
 A_{d,\sigma}=\frac12\int_{\Sph^{d-1}}|\omega_d|^\sigma\dd\omega
 =\frac{\pi^{(d-1)/2}\Gamma((1+\sigma)/2)}{\Gamma((d+\sigma)/2)},
\end{equation}
and define
\begin{equation}\label{eq:mean-distance}
 \frac1{m_{\sigma,\Omega}(x)^\sigma}
 =\frac1{2A_{d,\sigma}}\int_{\Sph^{d-1}}
 \frac{\dd\omega}{d_{\omega,\Omega}(x)^\sigma}.
\end{equation}
If the integral is zero, set $m_{\sigma,\Omega}(x)=\infty$. This is the averaged distance used in~\cite[Theorem~1.2]{LS}.

\begin{corollary}\label{cor:general-mean-distance}
Under the assumptions of Theorem~\ref{thm:general-directional}, every $u\in C_c^\infty(\Omega)$ satisfies
\begin{equation}\label{eq:general-mean-distance}
 \E_\Omega[u]\ge C_{d,s,p,q}
 \int_\Omega\frac{|u(x)|^q}{m_{sq,\Omega}(x)^{sq}}\dd x,
 \qquad
 C_{d,s,p,q}=\left(\frac{|\Sph^{d-1}|}{2}\right)^{q/p-1}
 A_{d,sq}J_0^{q/p}.
\end{equation}
If, for some $K>0$,
\begin{equation}\label{eq:mean-distance-comparison}
 m_{sq,\Omega}(x)\le K\delta_\Omega(x)
 \quad\text{for almost every }x\in\Omega,
\end{equation}
then
\begin{equation}\label{eq:general-boundary-corollary}
 \E_\Omega[u]\ge C_{d,s,p,q}K^{-sq}
 \int_\Omega\frac{|u(x)|^q}{\delta_\Omega(x)^{sq}}\dd x.
\end{equation}
\end{corollary}
\begin{proof}
For $q<p$, apply the reverse H\"older inequality with exponent $q/p$
to $B_\omega[u]^{p/q}$ and $1$ on $(\Sph^{d-1},\dd\omega/2)$.
For $q=p$ the first step is an equality. Tonelli's theorem and
\eqref{eq:mean-distance} then give
\begin{align*}
 \left[\frac12\int_{\Sph^{d-1}}B_\omega[u]^{p/q}\dd\omega\right]^{q/p}
 &\ge\left(\frac{|\Sph^{d-1}|}{2}\right)^{q/p-1}
 \frac12\int_{\Sph^{d-1}}B_\omega[u]\dd\omega\\
 &=\left(\frac{|\Sph^{d-1}|}{2}\right)^{q/p-1}
 A_{d,sq}\int_\Omega\frac{|u(x)|^q}{m_{sq,\Omega}(x)^{sq}}\dd x.
\end{align*}
Combining this bound with Theorem~\ref{thm:general-directional}
proves \eqref{eq:general-mean-distance}. Substituting
\eqref{eq:mean-distance-comparison} gives \eqref{eq:general-boundary-corollary}.
\end{proof}

When $p=q$, we have $C_{d,s,p,p}=A_{d,sp}J_0=D_0$, and
\eqref{eq:general-directional} and \eqref{eq:general-mean-distance} coincide.
In view of \eqref{eq:diagonal}, this recovers the inequality of Loss and
Sloane~\cite[Theorem~1.2]{LS} with their parameter $\alpha=sp$.

Suppose that $q<p$ and $d\ge2$. Since $t\mapsto t^{q/p}$ is strictly
concave and $\omega\mapsto|\omega_d|^{sp}$ is not almost everywhere
constant on $\Sph^{d-1}$, Jensen's inequality gives
\begin{align*}
 \frac{2A_{d,sq}}{|\Sph^{d-1}|}
 &=\frac{1}{|\Sph^{d-1}|}\int_{\Sph^{d-1}}
 \bigl(|\omega_d|^{sp}\bigr)^{q/p}\dd\omega\\
 &<\left(\frac{2A_{d,sp}}{|\Sph^{d-1}|}\right)^{q/p}.
\end{align*}
Consequently,
\[
 C_{d,s,p,q}<(A_{d,sp}J_0)^{q/p}=D_0.
\]
In particular, on $H$ we have $m_{sq,H}(x)=x_d$ by
\eqref{eq:mean-distance}. When $\T_0(H)<\infty$, the passage from the
angular norm in \eqref{eq:general-directional} to the average in
\eqref{eq:general-mean-distance} thus reduces the sharp coefficient
$D_0$ to $C_{d,s,p,q}$.

\Needspace{15\baselineskip}
\subsection{A punctured-space example}
Removing a point leaves the regional energy unchanged but alters the
distance to the boundary. At $sq=d$ this produces an example in which
the ordinary boundary-distance inequality has best constant zero.

\begin{proposition}\label{prop:punctured-space}
Let $d\ge2$, $d<q\le p<\infty$, $s=d/q$ and $\Omega=\R^d\setminus\{0\}$.
Then $sq>1$ and $\T_0(\Omega)<\infty$, but
\begin{equation}\label{eq:punctured-infimum}
 \inf_{0\ne u\in C_c^\infty(\Omega)}
 \frac{\E_\Omega[u]}{\displaystyle\int_\Omega |u(x)|^q|x|^{-sq}\dd x}=0.
\end{equation}
\end{proposition}
\begin{proof}
Here $sq=d>1$, $s<1$ and $\gamma=d+dq/p>d$, so $\T_0(\Omega)<\infty$.
We construct functions whose energies stay bounded while the Hardy
integrals grow logarithmically. Choose $\varphi\in C_c^\infty(\R^d)$
with $0\le\varphi\le1$, $\varphi=1$ on $B_1$ and $\varphi=0$ outside
$B_2$. For $R>4$ set
\[
 u_R(x)=\varphi(x/R)-\varphi(x)\in C_c^\infty(\Omega).
\]
The two terms cancel on $B_1$, and $u_R$ vanishes outside $B_{2R}$.
Since the omitted point has Lebesgue measure zero, we can take both
integrals in the energy over $\R^d$. The estimates in the proof of
Lemma~\ref{lem:tail} with unit weights give $\E_{\R^d}[\varphi]<\infty$
because $\gamma>d$. Changing variables $x=RX$ and $y=RY$ gives
\[
 \E_{\R^d}[\varphi(\cdot/R)]
 =R^d(R^{-sp})^{q/p}\E_{\R^d}[\varphi]
 =R^{d-sq}\E_{\R^d}[\varphi]
 =\E_{\R^d}[\varphi],
\]
where the last equality follows from $sq=d$. Hence, by the triangle
inequality for the mixed norm,
\[
 \E_\Omega[u_R]^{1/q}
 =\E_{\R^d}[u_R]^{1/q}
 \le\E_{\R^d}[\varphi(\cdot/R)]^{1/q}
       +\E_{\R^d}[\varphi]^{1/q}
 =2\E_{\R^d}[\varphi]^{1/q}.
\]
Since $u_R=1$ on $\{2<|x|<R\}$ and $\delta_\Omega(x)=|x|$,
\begin{align*}
 \int_\Omega |u_R(x)|^q\delta_\Omega(x)^{-sq}\dd x
 &\ge |\Sph^{d-1}|\int_2^R\frac{\dd r}{r}
 =|\Sph^{d-1}|\log(R/2),\\
 \frac{\E_\Omega[u_R]}{\displaystyle\int_\Omega |u_R|^q\delta_\Omega^{-sq}\dd x}
 &\le\frac{2^q\E_{\R^d}[\varphi]}{|\Sph^{d-1}|\log(R/2)}
 \longrightarrow0\qquad\text{as }R\to\infty.
\end{align*}
This proves \eqref{eq:punctured-infimum}.
\end{proof}

For each $x\ne0$, the line through $x$ meets the missing point only
when $\omega=\pm x/|x|$. These two directions have surface measure zero
because $d\ge2$. Thus $m_{sq,\Omega}(x)^{-sq}=0$ for every $x\in\Omega$.
Tonelli's theorem also gives $B_\omega[u]=0$ for almost every $\omega$,
so the right-hand side of \eqref{eq:general-directional} vanishes.

\endgroup

\clearpage
\section*{Use of AI tools in the research process}
During the research process, the authors used ChatGPT and Codex (OpenAI)
as auxiliary tools in discussions of proof strategies and checks of
intermediate calculations and limit arguments. The authors reviewed and
verified all mathematical arguments and references retained in the
manuscript, revised the assisted material as needed, and take full
responsibility for the mathematical results and proofs.

\section*{Declaration of competing interest}
The authors declare that they have no financial or non-financial
competing interests related to this work.

\section*{Declaration of generative AI and AI-assisted technologies in the manuscript preparation process}
During the preparation of this work, the authors used ChatGPT and Codex
(OpenAI) to assist with language revision, the organization and exposition
of the manuscript, and \LaTeX{} editing. The authors reviewed and edited
the assisted content as needed and take full responsibility for the
content of the published article.


\begingroup
\small
\begin{thebibliography}{9}
\setlength{\itemsep}{3pt plus 1pt minus 1pt}
\bibitem{BD} K. Bogdan and B. Dyda,
The best constant in a fractional Hardy inequality,
\textit{Math. Nachr.} \textbf{284} (2011), 629--638.
\bibitem{CMMR} A. Carbery, V. Maz'ya, M. Mitrea and D. Rule,
The integrability of negative powers of the solution of the Saint Venant problem,
\textit{Ann. Sc. Norm. Super. Pisa Cl. Sci.} (5) \textbf{13} (2014), 465--531.
\href{https://doi.org/10.2422/2036-2145.201106_006}{doi:10.2422/2036-2145.201106\_006}.
\bibitem{CJTZ}J. Cao, Y. Jin, L. Tang, C. Zhu, Sharpness transitions for weighted Triebel–Lizorkin Hardy inequalities with p < q.
\href{https://arxiv.org/abs/2610.32671}{arXiv:2610.32671}.
\bibitem{DK} B. Dyda and M. Kijaczko,
Sharp weighted fractional Hardy inequalities,
\textit{Studia Math.} \textbf{274} (2024), 153--171.
\href{https://arxiv.org/abs/2210.06760v3}{arXiv:2210.06760v3}.
\bibitem{FS} R. L. Frank and R. Seiringer,
Sharp fractional Hardy inequalities in half-spaces,
in \textit{Around the Research of Vladimir Maz'ya I},
International Mathematical Series \textbf{11}, Springer, 2010, pp. 161--167.
\bibitem{IV1} L. Ihnatsyeva and A. V. V\"ah\"akangas,
Hardy inequalities in Triebel--Lizorkin spaces,
\textit{Indiana Univ. Math. J.} \textbf{62} (2013), 1785--1807.
\href{https://arxiv.org/abs/1209.5840}{arXiv:1209.5840}.
\bibitem{IV2} L. Ihnatsyeva and A. V. V\"ah\"akangas,
Hardy inequalities in Triebel--Lizorkin spaces II. Aikawa dimension,
\textit{Ann. Mat. Pura Appl.} (4) \textbf{194} (2015), 479--493.
\href{https://arxiv.org/abs/1302.5295}{arXiv:1302.5295}.
\bibitem{K} M. Kijaczko,
Best constants for Hardy inequalities in Triebel--Lizorkin spaces,
\href{https://arxiv.org/abs/2512.18688v1}{arXiv:2512.18688v1}, 2025.
\bibitem{LS} M. Loss and C. Sloane,
Hardy inequalities for fractional integrals on general domains,
\textit{J. Funct. Anal.} \textbf{259} (2010), 1369--1379.
\href{https://arxiv.org/abs/0907.3054}{arXiv:0907.3054}.
\end{thebibliography}
\endgroup
\end{document}